\documentclass[11pt,a4paper]{amsart}
\usepackage[T1]{fontenc}
\usepackage{amsmath,amssymb,amsthm,mathrsfs}
\IfFileExists{lmodern.sty}{\usepackage{lmodern}}{}
\usepackage[hmargin=27mm,vmargin=25mm]{geometry}
\IfFileExists{microtype.sty}{\usepackage[expansion=false]{microtype}}{}
\usepackage[hidelinks]{hyperref}
\hypersetup{pdftitle={IA Automorphisms of Free Metabelian Associative Algebras},pdfauthor={Constantinos E. Kofinas and Ualbai Umirbaev},pdfkeywords={metabelian associative algebra, IA automorphism, Chein automorphism, Fox derivative, stable wildness}}
\allowdisplaybreaks[1]
\numberwithin{equation}{section}
\newtheorem{theorem}{Theorem}[section]
\newtheorem{lemma}[theorem]{Lemma}
\newtheorem{proposition}[theorem]{Proposition}
\newtheorem{corollary}[theorem]{Corollary}
\newtheorem{maintheorem}{Theorem}

\theoremstyle{definition}

\theoremstyle{remark}
\newtheorem{remark}[theorem]{Remark}
\DeclareMathOperator{\Aut}{Aut}
\DeclareMathOperator{\IAut}{IAut}

\DeclareMathOperator{\TAut}{TAut}
\DeclareMathOperator{\ATAut}{ATAut}
\DeclareMathOperator{\GL}{GL}
\DeclareMathOperator{\SL}{SL}
\DeclareMathOperator{\Mat}{Mat}

\DeclareMathOperator{\tr}{tr}
\DeclareMathOperator{\diag}{diag}

\title[IA automorphisms of metabelian associative algebras]{IA Automorphisms of Free Metabelian Associative Algebras}
\author{Constantinos E. Kofinas}
\address{Department of Mathematics, University of the Aegean, Karlovassi 83200, Samos, Greece}
\email{kkofinas@aegean.gr}
\author{Ualbai Umirbaev}
\address{Department of Mathematics, Wayne State University, Detroit, MI 48202, USA}
\address{Center for Theoretical and Applied Algebra, Al-Farabi Kazakh National University,\newline Almaty, 050040, Kazakhstan}
\email{umirbaev@wayne.edu}
\date{}
\begin{document}
\begin{abstract}
Let $K$ be a field and let $M_n$ be the free metabelian associative
algebra of rank $n$ over $K$, with free generators $b_1,\ldots,b_n$.
For $n\geq4$, every IA automorphism of $M_n$ is a product of conjugates
of IA Chein automorphisms by elements of the group generated by the
linear automorphisms and the elementary automorphism $b_1\mapsto b_1+b_2b_3$
fixing the other generators.
We construct an equivariant homomorphism from the IA group to the direct
sum of two modules of polynomial differential two-forms, surjective for
$n\geq4$ and for $n=3$ in characteristic different from two. For $n\geq3$,
there exist stably wild homogeneous IA Chein automorphisms of arbitrarily
high degree, and an IA automorphism is stably tame if and only if it lifts to a free
associative automorphism after adjoining finitely many fixed free
generators, or equivalently belongs to the kernel of this homomorphism. In characteristic zero and rank at least five, the
kernel coincides with the tame IA subgroup, and any $n-3$ prescribed
coordinates of an IA automorphism extend to a tame automorphism. This
bound is optimal. In characteristic zero and rank at least four, the
augmentation-preserving almost tame group is generated by the linear
group and a degree-wise irredundant list of six automorphisms with
homogeneous increments of degrees $2,2,3,3,4,4$, or by the linear group
and one inhomogeneous automorphism of degree four. The two specified
generating subgroups coincide in characteristic different from two,
but neither is the whole augmentation-preserving almost tame group
in positive characteristic for $n\geq4$.
\end{abstract}
\maketitle

\section{Introduction}

Let $K$ be an arbitrary field and $n\geq3$, unless otherwise specified.
Let $F_n=K\langle x_1,\ldots,x_n\rangle$ be the free unital associative
algebra and $C$ its commutator ideal. Write $M_n=F_n/C^2$, $J=C/C^2$ and
$P=M_n/J=K[t_1,\ldots,t_n]$, where $b_i=x_i+C^2$ and $t_i=b_i+J$ for
$1\leq i\leq n$. Unless otherwise specified, indices of free generators
and polynomial variables range from $1$ to $n$. The bracket denotes the associative commutator
$[a,b]=ab-ba$. The algebra $M_n$ is free in the variety defined by
$[a,b][c,d]=0$. Indeed,
$[a,b]r[c,d]=[a,b][rc,d]-[a,b][r,d]c=0$ under this identity.
The quotient maps induce natural homomorphisms
$\Aut(F_n)\to\Aut(M_n)$ and $\pi:\Aut(M_n)\to\Aut(P)$.
For an endomorphism $\alpha$ of $F_n$ or $M_n$, write $\bar\alpha$
for the induced endomorphism of $P$. An automorphism of $M_n$ is IA
if it induces the identity on $P$. Write $G=\IAut(M_n)=\ker\pi$.

An elementary automorphism fixes all but one free generator and maps
that generator to a nonzero scalar multiple of itself plus an element
of the subalgebra generated by the remaining generators. A Chein
automorphism fixes all but one free generator. The tame and almost tame
subgroups, generated by elementary and Chein automorphisms, are denoted
by $T=\TAut(M_n)$ and $\ATAut(M_n)$, respectively. A subscript $0$ denotes
preservation of the augmentation $M_n\to K$, mapping each $b_i$ to zero.
An automorphism is tame if it belongs to $T$, and wild
otherwise. An automorphism is stably tame if it becomes tame after
adjoining finitely many free generators which it fixes, and stably wild
otherwise. A tame coordinate is the image of a free generator under a
tame automorphism. Write $\TAut(P)$ for the subgroup of $\Aut(P)$
generated by elementary polynomial automorphisms.

The description of the IA group by matrices over a polynomial ring is
based on the two-sided derivative of \cite{Umirbaev1995}; see also
\cite[Sections~3--4]{UmirbaevAnick}. Our generation proof uses special
matrices and successive elimination of difference variables, following
the methods developed in \cite{UmirbaevLieI,UmirbaevLieII}.
Related trace obstructions in the metabelian Lie case are studied in
\cite{MiasnikovShestakov,UmirbaevWild}.

Let $\Gamma_n$ be the subgroup of $G$ generated by IA Chein automorphisms.
Let $\mathscr S_n$ consist of the nonzero scalings of single generators,
the elementary linear additions $b_i\mapsto b_i+\lambda b_j$ with $i\ne j$,
and the elementary automorphisms $b_i\mapsto b_i+\lambda b_jb_k$ with
$i,j,k$ pairwise distinct. Here $\lambda\in K$ and all unspecified
generators are fixed. The set $\mathscr S_n$ is closed under inverses.
Identify $\GL_n(K)$ with the group of linear automorphisms of $M_n$.
Write $q$ for the elementary automorphism $b_1\mapsto b_1+b_2b_3$
fixing the other generators. Then
$Q_n=\langle\mathscr S_n\rangle=\langle\GL_n(K),q\rangle$.

\begin{maintheorem}[IA factorization]\label{thm:main}\label{thm:generation}
Let $n\geq4$. Then
\[
\begin{aligned}
 G&=\langle\tau\gamma\tau^{-1}:\tau\in T,\ \gamma\in\Gamma_n\rangle\\
  &=\langle\tau\gamma\tau^{-1}:\tau\in Q_n,\ \gamma\in\Gamma_n\rangle.
\end{aligned}
\]
In particular, $G\subseteq\langle\Gamma_n,\mathscr S_n\rangle$ and
$G\subseteq\ATAut_0(M_n)$. Moreover,
$\ATAut(M_n)=\pi^{-1}(\TAut(P))$.
\end{maintheorem}

The second equality concerns normal generation of $G$, not generation
of $T$ by $Q_n$. In positive characteristic the polynomial image of
$Q_n$ is a proper subgroup of the augmentation-preserving polynomial
tame group; see Proposition~\ref{end:positive-characteristic} and the
paragraph following its proof.

Let $\Omega^q_{P/K}$ denote the module of polynomial differential
$q$-forms. For $g\in\Aut(P)$, write $g^*$ for the action on these
modules obtained by replacing $t_i$ with $g(t_i)$ and $\mathrm dt_i$
with $\mathrm d(g(t_i))$. Write $\partial_i=\partial/\partial t_i$.

\begin{maintheorem}[Trace homomorphism]\label{intro:trace}\label{tr:trace}
There is a homomorphism
\[
 \Psi=(\mu,\omega):G\longrightarrow
 \Omega^2_{P/K}\oplus\Omega^2_{P/K}.
\]
For $\alpha\in\Aut(M_n)$ and $\varphi\in G$,
\[\Psi(\alpha\varphi\alpha^{-1})=\bar\alpha^*\Psi(\varphi).\]
The homomorphism $\Psi$ commutes with adjoining free generators and
vanishes on every IA automorphism induced by an automorphism of $F_n$.
In particular, it vanishes on $T\cap G$. If $\Psi(\varphi)\ne0$, then $\varphi$ is
stably wild and does not lift to a free associative automorphism,
even after adjoining free generators. The homomorphism $\Psi$ is
surjective if $n\geq4$, or if $n=3$ and $\operatorname{char}K\ne2$.
\end{maintheorem}

An automorphism is stably liftable if, after adjoining finitely many
free generators which it fixes, it is induced by an automorphism of
the free associative algebra of the enlarged rank.

\begin{maintheorem}[Stable tameness]\label{thm:stable}
For $\varphi\in G$, the following conditions are equivalent:
\begin{enumerate}
\item[(i)] $\varphi$ is stably tame.
\item[(ii)] $\varphi$ is stably liftable.
\item[(iii)] $\Psi(\varphi)=0$.
\end{enumerate}
If these conditions hold, the extension of $\varphi$ fixing the
additional free generators is tame in $M_{n+1}$ for $n\geq4$ and in
$M_5$ for $n=3$.
\end{maintheorem}

\begin{maintheorem}[Tameness]\label{thm:criterion}
Let $\operatorname{char}K=0$ and $n\geq5$. For $\varphi\in G$, the following
conditions are equivalent: $\varphi$ is tame, $\varphi$ lifts to an
automorphism of $F_n$, $\varphi$ is stably tame, $\varphi$ is stably
liftable, and $\Psi(\varphi)=0$.
\end{maintheorem}

\begin{maintheorem}[Tame coordinates]\label{thm:coordinate}
Let $\operatorname{char}K=0$ and $n\geq5$. Let $\varphi\in\Aut(M_n)$
induce a tame automorphism of $P$. For every subset
$I\subseteq\{1,\ldots,n\}$ with $|I|\leq n-3$, there exists $\tau\in T$
such that $\tau(b_i)=\varphi(b_i)$ for all $i\in I$. In particular,
every coordinate of an IA automorphism is tame.
\end{maintheorem}
The bound $n-3$ is optimal; see Proposition~\ref{prop:coordinate-sharpness}.

For $1\leq i\leq n$ and $h\in M_n$, write $C_i(h)$ for the endomorphism mapping $b_i$ to
$b_i+h$ and fixing the other generators. Write $c=[b_2,b_3]$.
For $n\geq4$, consider the following automorphisms, with the degrees
of the polynomials added to $b_1$ in the last column:
\[
\begin{array}{ccl@{\qquad}c}
\varepsilon&=&C_1(b_2^2)&2\\
\sigma&=&C_1(c)&2\\
\rho&=&C_1(b_1c)&3\\
\tau&=&C_1([c,b_1])&3\\
\alpha&=&C_1(b_1^2c)&4\\
\chi&=&C_1(b_1[c,b_1])&4
\end{array}
\]
\begin{maintheorem}[Generation modulo linear automorphisms]\label{main:theorem}
Let $\operatorname{char}K=0$ and $n\geq4$. Then
\[
 \ATAut_0(M_n)=\langle\GL_n(K),\varepsilon,\sigma,\rho,\tau,\alpha,\chi\rangle.
\]
Each of the six maps lies outside the subgroup generated by the linear
group and the other listed maps of lower or equal degree.
Let $c'=[b_2,b_4]$. The map fixing $b_2,\ldots,b_n$ and sending $b_1$ to
$b_1+b_2^2+(1+b_1+b_1^2)c+(1+b_1)[c',b_1]$ is an automorphism $\Theta$,
and $\ATAut_0(M_n)=\langle\GL_n(K),\Theta\rangle$.
Thus one nonlinear generator is necessary and sufficient modulo the
linear group when the element added to a generator need not be homogeneous. By adjoining
translations, we obtain the corresponding generation of $\ATAut(M_n)$.
\end{maintheorem}

The assertion about the six maps does not determine the minimum cardinality of a homogeneous generating set modulo the linear group.
The degree-wise irredundancy and the equality of the two specified
generating subgroups hold over every field of characteristic different
from two, by Theorem~\ref{end:independence-thm} and
Proposition~\ref{end:compression-prop}. In contrast, the generation
assertions with these specified maps fail in every positive characteristic;
see Proposition~\ref{end:positive-characteristic}.
Section~\ref{alg:section} contains the matrix description of IA
automorphisms. In Sections~\ref{fact:section} and \ref{tr:section} we
prove Theorems~\ref{thm:main} and \ref{intro:trace}, respectively.
Section~\ref{assoc:stable} concerns stable tameness, and
Section~\ref{end:families} contains applications to homogeneous and
inner automorphisms. In Section~\ref{assoc:tameness} we prove
Theorems~\ref{thm:criterion} and \ref{thm:coordinate} and give homogeneous
representatives of the trace quotient in characteristic zero. In Section~\ref{tame:section}
we prove Theorem~\ref{main:theorem}.

\section{Preliminaries}\label{alg:section}

Retain the notation of Section~1. A bar also denotes the image of an
element of $F_n$ or $M_n$ in $P$. An IA endomorphism is an endomorphism
inducing the identity on $P$. Products of automorphisms
mean composition $(\alpha\beta)(f)=\alpha(\beta(f))$, and group
commutators are $[g,h]=ghg^{-1}h^{-1}$.

Let $R_n=K[\ell_1,\ldots,\ell_n,r_1,\ldots,r_n]$ be the polynomial ring in
$2n$ independent indeterminates. Write $\ell=(\ell_1,\ldots,\ell_n)$ and
$r=(r_1,\ldots,r_n)$, so that $R_n=K[\ell,r]$. For $f\in P$, denote by
$f(\ell)$ and $f(r)$ the polynomials obtained by replacing $t_i$ with
$\ell_i$ and $r_i$, respectively.

Since $J^2=0$, for $c\in J$ we obtain
$b_ib_jc-b_jb_ic=[b_i,b_j]c=0$ and
$cb_ib_j-cb_jb_i=c[b_i,b_j]=0$. Left and right multiplication commute
by associativity. Thus $J$ is an $R_n$-module with $\ell_i c=b_ic$ and
$r_ic=cb_i$. Since the commutators $[b_j,b_k]$, $1\leq j<k\leq n$,
generate $J$ as a two-sided ideal, they generate $J$ over $R_n$.
Every IA endomorphism $\varphi$ acts $R_n$-linearly on $J$, by the
inclusions $\varphi(b_i)-b_i\in J$ and the equality $J^2=0$.

Write $d_i=\ell_i-r_i$ and $d=(d_1,\ldots,d_n)$, so that
$R_n=K[r,d]$. Let $\mathfrak d=(d_1,\ldots,d_n)R_n$, the kernel of
the homomorphism $R_n\to K[r]$ mapping $\ell_i$ to $r_i$ and fixing
$r_i$ for every $i$. We also regard $d$ as the $R_n$-linear map
$R_n^n\to R_n$ defined by $z\mapsto dz$. Write $I_m$ for the identity
matrix of size $m$, and $e_i$ and $E_{ij}=e_ie_j^{\mathsf T}$ for the
standard columns and matrix units of the relevant size.
For $1\leq j\ne k\leq n$, write $v_{jk}=d_ke_j-d_je_k$.
Then $v_{kj}=-v_{jk}$.

The algebra of triangular matrices with diagonal entries in $R_n$ and
upper-right entries in $R_n^n$ has commutator ideal of square zero.
Consider the homomorphism from $M_n$ to this algebra determined by
\[
 b_i\longmapsto\begin{pmatrix}\ell_i&e_i\\0&r_i\end{pmatrix},
 \qquad 1\leq i\leq n.
\]
For $f\in M_n$, denote by $\nu(f)$ the upper-right entry of its image.
Thus $\nu(b_i)=e_i$ and
$\nu(fg)=\bar f(\ell)\nu(g)+\nu(f)\bar g(r)$ for $f,g\in M_n$.
Since $\bar c=0$ for $c\in J$, the product formula implies that
$\nu(b_ic)=\ell_i\nu(c)$ and $\nu(cb_i)=r_i\nu(c)$. Thus $\nu$ is
$R_n$-linear on $J$ and $\nu([b_j,b_k])=d_je_k-d_ke_j=-v_{jk}$
for $j\ne k$.
By \cite[Lemma~1 and p.~789]{Umirbaev1995}, the restriction of $\nu$
to $J$ is an $R_n$-module isomorphism from $J$ onto $\ker d$.
In particular, $J$ is torsion-free over $R_n$ and
$\ker d=\sum_{1\leq j<k\leq n}R_nv_{jk}$.

For any subset $S\subseteq\{1,\ldots,n\}$, a relation
$\sum_{i\in S}d_i a_i=0$ over $R_n$ implies
$\sum_{i\in S}a_ie_i\in\sum_{i<j,\ i,j\in S}R_nv_{ij}$.
Indeed, induct on $|S|$, the cases $|S|\leq1$ being immediate.
Choose $m=\max S$ and set $d_m=0$. By induction, the specialized column on $S\setminus\{m\}$ is a
combination of the $v_{ij}$ with $i,j\in S\setminus\{m\}$.
Subtracting this combination from the original column, we may assume
$a_i=d_mh_i$ for $i\in S\setminus\{m\}$. Then
$a_m=-\sum_{i\in S\setminus\{m\}}d_i h_i$ and the remaining column
is $\sum_{i\in S\setminus\{m\}}h_iv_{im}$.
This calculation also holds in the polynomial ring in the variables
$r$ and $d_i$ with $i\in S$.

The module $J$ has generators $[b_j,b_k]$, $1\leq j<k\leq n$, and defining relations
\[
 d_i[b_j,b_k]-d_j[b_i,b_k]+d_k[b_i,b_j]=0,
 \qquad 1\leq i<j<k\leq n.
\]

The ordered monomials $b_1^{a_1}\cdots b_n^{a_n}$, $a_i\geq0$, together
with the elements
\[
 [b_i,b_j,b_{k_1},\ldots,b_{k_s}]b_1^{a_1}\cdots b_n^{a_n},
 \qquad i>j,\quad j\leq k_1\leq\cdots\leq k_s,\quad s\geq0,
\]
form a $K$-basis of $M_n$. Here the iterated commutators are
left-normed. Indeed, the ordered monomials span $M_n$ modulo $J$.
Since $R_n=K[r,d]$, every element of $J$ is a linear combination of
iterated commutators followed by ordered right multipliers.
The right adjoints on $J$ commute. If an adjoint index $k$ is smaller
than both initial bracket indices $i,j$, use
$d_k[b_i,b_j]=d_i[b_k,b_j]-d_j[b_k,b_i]$ to move $k$ to the second
bracket position after reversing the two bracket indices.
Antisymmetry and the commutativity of the right adjoints then give the
indicated ordering. The $\nu$-image of each displayed commutator term is
\[
 (-1)^s(d_ie_j-d_je_i)d_{k_1}\cdots d_{k_s}
 r_1^{a_1}\cdots r_n^{a_n}.
\]
Order the module positions by $e_n>\cdots>e_1$. The leading position
is $e_i$, and the smallest $d$-index in its monomial is $j$.
Thus the leading monomial determines all the indices and exponents.
These leading monomials are distinct, so the displayed commutator
terms are linearly independent. The ordered monomials are linearly
independent modulo $J$. The same ordering calculation uses only the
stated relations among the commutators and commutativity of the
coefficient variables. Thus in the module defined by those generators
and relations the ordered commutator terms also span. Their images
in $J$ are linearly independent, so there are no further relations.

For an endomorphism $\alpha$ of $M_n$, denote by $M_\alpha$ its Jacobian
matrix, with columns $\nu(\alpha(b_i))$, $1\leq i\leq n$. For $p\in R_n$,
denote by $p^\alpha$ the polynomial obtained by substituting
$\bar\alpha(t_i)(\ell)$ and $\bar\alpha(t_i)(r)$ for $\ell_i$ and $r_i$,
respectively. This substitution is applied entrywise to rows, columns
and matrices. By induction on words in the free generators, using the
product formula for $\nu$, we obtain
$\nu(\alpha(f))=M_\alpha\nu(f)^\alpha$ for every $f\in M_n$.
Thus $M_{\alpha\beta}=M_\alpha M_\beta^\alpha$ for endomorphisms
$\alpha,\beta$ of $M_n$. If $\alpha\in\Aut(M_n)$, then
$M_\alpha^{-1}=M_{\alpha^{-1}}^\alpha$.
Since $\overline{\beta\varphi}=\bar\beta$ for $\varphi\in G$ and
$\beta\in\Aut(M_n)$, the chain rule implies that
\begin{equation}\label{eq:conjugation}
 M_{\beta\varphi\beta^{-1}}
 =M_\beta M_\varphi^\beta M_\beta^{-1}.
\end{equation}
By induction on words, using the product formula for $\nu$, we obtain
$d\nu(f)=\bar f(\ell)-\bar f(r)$ for every $f\in M_n$. Taking
$f=\alpha(b_i)$ for every $i$, we obtain $dM_\alpha=d^\alpha$.

\begin{lemma}\label{alg:matrix}\label{lem:matrixmodel}
The map $\varphi\mapsto M_\varphi$ is an isomorphism from $G$ onto
\[
 G_n=\{A\in\SL_n(R_n):dA=d\}.
\]
Moreover, $A\equiv I_n\pmod{\mathfrak d}$ for every $A\in G_n$.
\end{lemma}
\begin{proof}
By \cite[Lemma~2]{Umirbaev1995}, the map
$\varphi\mapsto M_\varphi$ is an isomorphism from $G$
onto the subgroup of $\GL_n(R_n)$ consisting of
matrices $A$ satisfying $dA=d$.
Since the columns $v_{jk}$ generate $\ker d$,
every such matrix is congruent to $I_n$ modulo
$\mathfrak d$. Since $\det A\in K^\times$,
reducing modulo $\mathfrak d$ gives $\det A=1$.
\end{proof}

For $i,j,k\in\{1,\ldots,n\}$ pairwise distinct and
$p\in R_n$, denote by $\alpha_{i;jk}(p)$ the IA endomorphism mapping
$b_i$ to $b_i+p[b_j,b_k]$ and fixing the other free generators.
Its Jacobian matrix is $I_n-pv_{jk}e_i^{\mathsf T}$, and
$\alpha_{i;kj}(p)=\alpha_{i;jk}(-p)$.

The following lemma is the associative analogue of
\cite[Lemma~3]{UmirbaevLieI}.

\begin{lemma}\label{alg:chein}
Let $1\leq i\leq n$ and $h\in J$. The IA endomorphism $C_i(h)$ mapping
$b_i$ to $b_i+h$ and fixing the other free generators is an automorphism
if and only if
\[
 h\in J_i=\sum_{\substack{1\leq j<k\leq n\\j,k\ne i}}
 R_n[b_j,b_k].
\]
For $h,h'\in J_i$, $C_i(h)C_i(h')=C_i(h+h')$ and
$C_i(h)^{-1}=C_i(-h)$. In particular, $\Gamma_n$ is generated by the
automorphisms $\alpha_{i;jk}(p)$, where $i,j,k\in\{1,\ldots,n\}$
are pairwise distinct and $p\in R_n$.
\end{lemma}
\begin{proof}
Let $h\in J_i$. The endomorphism $C_i(h)$ acts $R_n$-linearly on $J$
and fixes every $[b_j,b_k]$ with $j,k\ne i$. Thus it fixes $J_i$
pointwise. For $h,h'\in J_i$, we have $C_i(h)(b_i+h')=b_i+h+h'$, so
$C_i(h)C_i(h')=C_i(h+h')$. In particular, $C_i(h)$ is an automorphism
with inverse $C_i(-h)$.

Conversely, suppose that $C_i(h)$ is an automorphism and write
$z=\nu(h)$. Its Jacobian matrix is $I_n+ze_i^{\mathsf T}$ with
determinant $1+z_i$. By Lemma~\ref{alg:matrix}, $1+z_i=1$, so $z_i=0$.
Since $dz=0$, we have $\sum_{j\ne i}d_jz_j=0$. By the preceding
calculation for $S=\{1,\ldots,n\}\setminus\{i\}$,
\[
 z\in\sum_{\substack{1\leq j<k\leq n\\j,k\ne i}}R_nv_{jk}=\nu(J_i).
\]
Since $\nu$ is injective on $J$, $h\in J_i$.

Since every $h\in J_i$ is a sum of elements $p_{jk}[b_j,b_k]$ with
$p_{jk}\in R_n$, the assertion concerning the generators of $\Gamma_n$
follows from the composition formula.
\end{proof}

Every Chein automorphism is a product of an elementary automorphism
and an IA Chein automorphism. Indeed, the induced polynomial
automorphism fixes all variables other than $t_i$, for some $i$, and
maps $t_i$ to $at_i+f$, where $a\in K^\times$ and $f$ is independent
of $t_i$. Choose an elementary automorphism of $M_n$ inducing this
polynomial automorphism. Composing its inverse with the given Chein
automorphism, we obtain an IA Chein automorphism.

Fix $j,k$ with $1\leq j<k\leq n$. For
$V=(V_1,\ldots,V_n)^{\mathsf T}\in R_n^n$ satisfying $V_j=V_k=0$,
write $\varphi_V=\prod_{i\ne j,k}\alpha_{i;jk}(V_i)$.
Since the factors fix $[b_j,b_k]$ and act $R_n$-linearly on $J$,
they commute and $\varphi_V(b_i)=b_i+V_i[b_j,b_k]$ for every $i$.
For another such column $V'$, $\varphi_V\varphi_{V'}=\varphi_{V+V'}$ and
$\varphi_V^{-1}=\varphi_{-V}$. Therefore,
$U_{jk}=\{\varphi_V:V\in R_n^n,\ V_j=V_k=0\}$ is an abelian
subgroup of $\Gamma_n$.

\section{Generation of IA automorphisms}\label{fact:section}

Throughout this section, $n\geq4$. The elementary linear automorphisms
in $\mathscr S_n$ generate the linear group $\GL_n(K)$. By conjugating
the automorphism $b_1\mapsto b_1+b_2b_3$ (fixing $b_2,\ldots,b_n$) by permutations and
nonzero scalings of the generator being changed, we obtain all the nonidentity quadratic
automorphisms in $\mathscr S_n$. Thus $\langle\mathscr S_n\rangle$ is
generated by the linear group and this single quadratic automorphism
over every field, including fields of characteristic two.

For a commutative ring $R$, an ideal $I$ of $R$ and $m\geq2$, denote
by $\SL_m(R,I)$ the kernel of reduction modulo $I$ on $\SL_m(R)$.
For distinct $i,j\in\{1,\ldots,m\}$ and $a\in R$, write
$T_{ij}(a)=I_m+aE_{ij}$.
Denote by $E_m(R)$ the subgroup generated by these matrices and by
$E_m(R,I)$ the normal closure in $E_m(R)$ of the matrices $T_{ij}(a)$
with $a\in I$.

Write $N_n=\langle\tau\gamma\tau^{-1}:
\tau\in Q_n,\ \gamma\in\Gamma_n\rangle$ and
denote by $\mathcal H_n$ its image under the Jacobian matrix
isomorphism of Lemma~\ref{alg:matrix}. Since $G$ is normal in $\Aut(M_n)$,
$N_n\subseteq G$. The subgroup $N_n$ contains $\Gamma_n$ and is
normalized by $Q_n$.
Let $u\in R_n^n$ satisfy $du=0$ and $u_i=0$ for some $1\leq i\leq n$.
The matrix $I_n+ue_i^{\mathsf T}$ has determinant one and
$d(I_n+ue_i^{\mathsf T})=d$. By Lemma~\ref{alg:matrix}, it is the
Jacobian matrix of an IA Chein automorphism, so
\begin{equation}\label{eq:onecol}
 I_n+ue_i^{\mathsf T}\in\mathcal H_n
 \qquad\text{if }du=0\text{ and }u_i=0.
\end{equation}
In particular, $\mathcal H_n$ is invariant under simultaneous
permutations of the rows, columns and pairs of variables
$(\ell_i,r_i)$, by equation~\eqref{eq:conjugation}.

Following \cite[Lemma~7]{UmirbaevLieII}, we call a matrix $A\in G_n$
special with respect to $q$, $1\leq q\leq n$, if $Ae_q=e_q$ and
every entry of $A-I_n$ outside its $q$-th row belongs to $d_qR_n$.
For $q=n$, write $d=(d',d_n)$, where $d'=(d_1,\ldots,d_{n-1})$.
A matrix fixing $e_n$ has the form
$A=\begin{pmatrix}B&0\\\rho&1\end{pmatrix}$.
If $B=I_{n-1}+d_nQ$, then $dA=d$ is equivalent to
$d_n(d'Q+\rho)=0$, and $\det A=\det B$. Since $d_n\ne0$ and $R_n$
is an integral domain, the special matrices with respect to $n$
are precisely the matrices
\[
 L_n(B)=\begin{pmatrix} B&0\\-d'Q&1\end{pmatrix},
 \qquad B=I_{n-1}+d_nQ\in\SL_{n-1}(R_n,d_nR_n).
\]
Projection onto the upper-left block is multiplicative and bijective
on these matrices, so $L_n$ is a homomorphism.

For the corresponding result in the Lie case, see
\cite[Proposition~5]{UmirbaevLieII}.

\begin{proposition}\label{prop:special}
Every special matrix belongs to $\mathcal H_n$.
\end{proposition}
\begin{proof}
By permuting the generators, it suffices to consider matrices special
with respect to $n$. Write $R=R_n$, $m=n-1$ and $I=d_nR$.
Let $\mathcal E$ be the subgroup of $\SL_m(R,I)$ consisting of the
matrices $B$ such that $L_n(B)\in\mathcal H_n$.
For distinct $i,j\in\{1,\ldots,m\}$ and $h\in R$,
$L_n(T_{ij}(d_nh))=I_n+hv_{in}e_j^{\mathsf T}\in\mathcal H_n$
by equation~\eqref{eq:onecol}. Thus $T_{ij}(d_nh)\in\mathcal E$.
Since $m\geq3$, by \cite[Proposition~4(1)]{UmirbaevLieII}, applied
to $R=K[r,d]$ and $I=d_nR$, we obtain $\SL_m(R,I)=E_m(R,I)$.
Let $\mathcal N$ be the normalizer of $\mathcal E$ in $\GL_m(R)$.
It suffices to prove that $E_m(R)\subseteq\mathcal N$.

Let $\beta\in\langle\mathscr S_n\rangle$ fix $b_n$ and write
\[
 M_\beta=\begin{pmatrix}M&0\\ *&1\end{pmatrix},
 \qquad M\in\GL_m(R).
\]
Since $d_n^\beta=d_n$, for $B\in\SL_m(R,I)$ the matrix
$M_\beta L_n(B)^\beta M_\beta^{-1}$ fixes $e_n$ and has upper-left
block $MB^\beta M^{-1}$ congruent to $I_m$ modulo $I$. By the
conjugation formula~\eqref{eq:conjugation}, this matrix belongs to $G_n$. By the
preceding description of special matrices, we obtain
$M_\beta L_n(B)^\beta M_\beta^{-1}=L_n(MB^\beta M^{-1})$.
For a set $\mathcal X$ of matrices over $R$, write
$\mathcal X^\beta=\{X^\beta:X\in\mathcal X\}$.
Since $\beta N_n\beta^{-1}=N_n$, conjugation by $\beta$ maps the
special matrices in $\mathcal H_n$ with respect to $n$ onto themselves. Therefore,
\begin{equation}\label{eq:specialnormalizer}
 M\mathcal E^\beta M^{-1}=\mathcal E,\qquad
 M\mathcal N^\beta M^{-1}=\mathcal N.
\end{equation}
Since coefficient substitution by $\beta$ is a ring automorphism
of $R$, the second equality follows from the first by taking
normalizers in $\GL_m(R)$.

Let $S=K+I$. The kernel of $E_m(S)\to E_m(K)$ is generated by the
matrices $CT_{ij}(a)C^{-1}$ with $C\in E_m(K)$, $a\in I$ and
$1\leq i\ne j\leq m$. Indeed, write
$T_{ij}(\lambda+a)=T_{ij}(a)T_{ij}(\lambda)$ with $\lambda\in K$
and move the constant factors to the right. Their product is the
reduction modulo $I$. Each of these conjugates belongs to $\mathcal E$
by equation~\eqref{eq:specialnormalizer}, applied to the linear
automorphism with matrix $\operatorname{diag}(C,1)$, whose coefficient
substitution maps $I$ onto itself. For $C\in E_m(K)$ and
$B\in\mathcal E\subseteq\SL_m(S,I)$, the normality of $E_m(S)$ in
$\GL_m(S)$ \cite[Corollary~1.4]{Suslin} implies $[C,B]\in E_m(S)$.
This commutator reduces to the identity modulo $I$, so it belongs to
$\mathcal E$. Hence $E_m(K)\subseteq\mathcal N$.

For $s\in\{1,n\}$, let $\beta\in\mathscr S_n$ map $b_3$ to either
$b_3+b_2b_s$ or $b_3+b_sb_2$, fixing the remaining generators.
By the product formula for $\nu$, the Jacobian matrices of these
automorphisms are, respectively,
\[
 I_n+(r_se_2+\ell_2e_s)e_3^{\mathsf T},\qquad
 I_n+(\ell_se_2+r_2e_s)e_3^{\mathsf T}.
\]
In each case the upper-left block of $M_\beta$ is
$M=I_m+ce_3^{\mathsf T}$ with $c\in R^m$. We obtain $c_3=0$ and
$c_2=r_s$ in the first case, $c_2=\ell_s$ in the second.
Then $M^{-1}=I_m-ce_3^{\mathsf T}$. Since $Me_1=e_1$ and
$e_2^{\mathsf T}M^{-1}=e_2^{\mathsf T}-c_2e_3^{\mathsf T}$,
\[
 MT_{12}(1)M^{-1}=I_m+e_1(e_2^{\mathsf T}-c_2e_3^{\mathsf T})
 =T_{12}(1)T_{13}(-c_2).
\]
Since $T_{12}(1)\in\mathcal N$ has constant entries, by
equation~\eqref{eq:specialnormalizer}, this product belongs to $\mathcal N$.
Thus $T_{13}(r_s),T_{13}(\ell_s)\in\mathcal N$ for $s=1,n$.
Applying equation~\eqref{eq:specialnormalizer} to permutation
automorphisms fixing $b_n$, and then conjugating by signed permutation
matrices of determinant one in $E_m(K)\subseteq\mathcal N$ and taking
inverses when necessary, we obtain
$T_{uv}(r_s),T_{uv}(\ell_s)\in\mathcal N$ for $1\leq s\leq n$ and
$1\leq u\ne v\leq m$.
For $a,b\in R$, the elementary matrix identities are
\[
 T_{ij}(a+b)=T_{ij}(a)T_{ij}(b),\qquad
 [T_{ih}(a),T_{hj}(b)]=T_{ij}(ab),
\]
where $i,j\in\{1,\ldots,m\}$ are distinct in the first identity and
$i,h,j\in\{1,\ldots,m\}$ are pairwise distinct in the second.
Since the variables $\ell_s,r_s$, $1\leq s\leq n$, generate $R$ over
$K$, these identities imply that $T_{ij}(a)\in\mathcal N$ for all
$a\in R$ and distinct $i,j\in\{1,\ldots,m\}$.
Therefore, $E_m(R)\subseteq\mathcal N$ and $\mathcal E=\SL_m(R,I)$.
\end{proof}

For related results in the Lie case, see
\cite[Proposition~2 and Corollary~3]{UmirbaevLieII}.

\begin{proposition}\label{prop:N}
For every $z\in\ker d$, the matrix $I_n+zd$ belongs to $\mathcal H_n$.
\end{proposition}
\begin{proof}
For $z\in\ker d$, write $N(z)=I_n+zd$. Since $dN(z)=d$ and
$\det N(z)=1+dz=1$, we obtain $N(z)\in G_n$. For $z,w\in\ker d$,
$N(z)N(w)=N(z+w)$.
Since the columns $v_{iq}$, $1\leq i<q\leq n$, generate $\ker d$,
by additivity and permutation of the generators it suffices to prove
that $N(fv_{1n})\in\mathcal H_n$ for every $f\in R_n$.
Let $A=N(fv_{1n})$, $t=d_n$ and
\[
 E=I_n+tv_{12}e_n^{\mathsf T},\qquad
 u=v_{12}+fv_{1n},\qquad S=I_n+tu(e_n-fe_2)^{\mathsf T}.
\]
By equation~\eqref{eq:onecol}, $E\in\mathcal H_n$.
Since $du=0$ and $(e_n-fe_2)^{\mathsf T}u=0$, we obtain $S\in G_n$.
Moreover, $Se_1=e_1$ and $u\equiv(d_2+ft)e_1\pmod{d_1R_n}$,
so $S$ is special with respect to $1$.
Since $Av_{12}=v_{12}$, we obtain $AEe_n=e_n+tu=Se_n$.
Thus $S^{-1}AE$ fixes $e_n$. Modulo $tR_n$, both $S$ and $E$ are the
identity, and $A-I_n$ is supported on its last row. Hence $S^{-1}AE$
is special with respect to $n$. By Proposition~\ref{prop:special},
$S,S^{-1}AE\in\mathcal H_n$, so $A\in\mathcal H_n$.
\end{proof}

\begin{proposition}\label{prop:elimination}
Let $1\leq s\leq n$ and $A\in G_n$. If
$A\equiv I_n\pmod{(d_s,\ldots,d_n)R_n}$, then there exists
$W\in\mathcal H_n$ such that
$W^{-1}A\equiv I_n\pmod{(d_s,\ldots,d_{n-1})R_n}$.
For $s=n$, the latter ideal is zero.
\end{proposition}
\begin{proof}
For the corresponding result in the Lie case, see
\cite[Lemmas~12, 13 and Proposition~6]{UmirbaevLieII}.
Write $A=I_n+[a_{ij}]$ and $t=d_n$. In this proof, a tilde denotes
the specialization $d_s=\cdots=d_{n-1}=0$ into the polynomial
subring $R_0=K[r,d_1,\ldots,d_{s-1},t]$ of $R_n$.
For $s=n$, this specialization is the identity.

For $1\leq i<n$, write $\widetilde a_{in}\equiv tc_i\pmod{t^2R_0}$
with $c_i\in K[r,d_1,\ldots,d_{s-1}]$. By the congruence assumption,
$\widetilde a_{nn}\in tR_0$. Comparing the coefficients of $t$ in
the last column of $\widetilde d(\widetilde A-I_n)=0$, we obtain
$\sum_{i<s}d_ic_i=0$. By equation~\eqref{eq:onecol},
\[
 I_n+t\sum_{i<s}c_ie_ie_n^{\mathsf T}\in\mathcal H_n.
\]

If $s<n-1$, for each $s\leq k<n$ choose
$h\in\{s,\ldots,n-1\}\setminus\{k\}$ and let
\[
 C_k=I_n+c_k(v_{kh}+v_{kn})(e_n-e_h)^{\mathsf T}.
\]
Since $d(v_{kh}+v_{kn})=0$ and $(e_n-e_h)^{\mathsf T}(v_{kh}+v_{kn})=0$,
we obtain $C_k\in G_n$. Moreover, $C_ke_k=e_k$ and
$v_{kh}+v_{kn}\equiv(d_h+t)e_k\pmod{d_kR_n}$. Thus $C_k$ is special
with respect to $k$. By Proposition~\ref{prop:special},
$C_k\in\mathcal H_n$. After specialization,
$\widetilde C_k=I_n+tc_ke_k(e_n-e_h)^{\mathsf T}$.

If $s=n-1$, write $k=n-1$ and let $d_kX+tY$ be the homogeneous
component of degree one in the difference variables of $A-I_n$,
where $X,Y$ are matrices over $K[r]$. By the congruence assumption,
this component has the indicated form. Since $d(d_kX+tY)=0$,
setting $t=0$ yields $d_k(d_1,\ldots,d_k,0)X=0$. Comparing
coefficients after cancellation of $d_k$, we obtain that all rows of
$X$ except the last vanish. The coefficient
of $d_k$ in $\det A=1$ implies $X_{nn}=\tr X=0$.
Comparing coefficients of $d_kt$ in the last column of
$d(d_kX+tY)=0$, we obtain $Y_{kn}=-X_{nn}=0$.
Since $Y_{kn}$ is the constant term of $c_k$ in $d_1,\ldots,d_{k-1}$,
we can write $c_k=\sum_{i<s}d_ig_{ki}$ with
$g_{ki}\in K[r,d_1,\ldots,d_{s-1}]$. By equation~\eqref{eq:onecol},
\[
 I_n+t\sum_{i<s}g_{ki}v_{ki}e_n^{\mathsf T}\in\mathcal H_n.
\]
Since $\widetilde v_{ki}=d_ie_k$ for $i<s$, this matrix specializes to
$I_n+tc_kE_{kn}$.
For $s=n$ no additional correction is required.

Let $C_0$ be the product of the matrices constructed above.
Since each specializes to a matrix congruent to $I_n$ modulo $tR_0$,
we obtain $\widetilde C_0 e_n\equiv e_n+t\sum_{i<n}c_ie_i\pmod{t^2R_0}$.
Let $A_0=\widetilde C_0^{-1}\widetilde A$. Then
$A_0\equiv I_n\pmod{tR_0}$ and
$A_0e_n\equiv\widetilde Ae_n-t\sum_{i<n}c_ie_i\pmod{t^2R_0}$.
Thus the first $n-1$ entries of $A_0e_n-e_n$ are divisible by $t^2$.

Write the first $n-1$ entries of $A_0e_n$ as $t^2F$ with
$F\in R_0^{n-1}$ and let $z=\binom{tF}{-d'F}\in\ker d$.
The equation $\widetilde d A_0e_n=t$ implies that the last entry of
$A_0e_n$ is $1-t\widetilde d'F$. Thus $A_0e_n=e_n+t\widetilde z$.
By Proposition~\ref{prop:N}, $N(z)\in\mathcal H_n$. Since
$\widetilde d A_0=\widetilde d$, we obtain
\[
 A'=\widetilde{N(z)}^{-1}A_0=A_0-\widetilde z\,\widetilde d.
\]
Thus $A'e_n=e_n$, and the upper-left block $B$ of $A'$ satisfies
$B\equiv I_{n-1}\pmod{tR_0}$. Since $\det A'=1$, $\det B=1$.
Since $\widetilde d A'=\widetilde d$, the description of special
matrices preceding Proposition~\ref{prop:special} implies that
$A'=\widetilde{L_n(B)}$, where $B$ is regarded in
$\SL_{n-1}(R_n,tR_n)$. By Proposition~\ref{prop:special},
$L_n(B)\in\mathcal H_n$. For $W=C_0N(z)L_n(B)\in\mathcal H_n$,
we obtain $\widetilde{W^{-1}A}=I_n$.
\end{proof}

\begin{proof}[Proof of Theorem~\ref{thm:main}]
Let $\varphi\in G$ and $A=M_\varphi$. By Lemma~\ref{alg:matrix},
$A\in G_n$ and $A\equiv I_n\pmod{\mathfrak d}$.
By Proposition~\ref{prop:elimination} and simultaneous permutations
of the rows, columns and variables, we successively reduce the
congruence ideal from $(d_1,\ldots,d_k)R_n$ to
$(d_1,\ldots,d_{k-1})R_n$, for $k=n,\ldots,1$.
Thus $A\in\mathcal H_n$, so $G=N_n$. Since $Q_n\subseteq T$ and $G$
is normal in $\Aut(M_n)$, both asserted equalities follow. Since the elements of
$\mathscr S_n$ are augmentation-preserving elementary automorphisms
and the IA Chein automorphisms preserve the augmentation, we obtain
$G\subseteq\langle\Gamma_n,\mathscr S_n\rangle\subseteq\ATAut_0(M_n)$.

Since Chein automorphisms induce elementary automorphisms of $P$,
$\ATAut(M_n)\subseteq\pi^{-1}(\TAut(P))$. Conversely, if
$\pi(\varphi)\in\TAut(P)$, choose $\tau\in T$ with
$\pi(\tau)=\pi(\varphi)$ by lifting the elementary factors of
$\pi(\varphi)$ to elementary automorphisms of $M_n$. Then
$\varphi\tau^{-1}\in G\subseteq\ATAut(M_n)$, so
$\varphi\in\ATAut(M_n)$.
\end{proof}

By Lemma~\ref{alg:chein} and permutation of the generators, one may take
$\gamma=\alpha_{1;23}(p)$ in the generating family of Theorem~\ref{thm:main},
where $p$ ranges over scalar multiples of monomials of $R_n$.

By \cite[Theorem~2]{Umirbaev1995}, $\pi:\Aut(M_n)\to\Aut(P)$ is
surjective over every field. Thus Theorem~\ref{thm:main} gives, for
$n\geq4$,
\[
 \Aut(M_n)/G\cong\Aut(P),\qquad
 \ATAut(M_n)/G\cong\TAut(P).
\]
In particular, $\ATAut(M_n)=\Aut(M_n)$ if and only if every polynomial
automorphism of $P$ is tame.

\section{Trace homomorphisms}\label{tr:section}

Consider the free associative algebra $\mathcal F=P\langle U_1,\ldots,U_n\rangle$
over the central coefficient ring $P$. Denote by $\mathfrak c$ its
commutator ideal and by $\Delta$ the ideal generated by $U_1,\ldots,U_n$.
Then $\mathcal F/\mathfrak c=P[u_1,\ldots,u_n]$, where $u_i=U_i+\mathfrak c$.
We grade $\mathcal F$ by total degree in the $U_i$, with $P$ of degree
zero. For $a\in\mathcal F$, write $a^{(q)}$ for its homogeneous component
of degree $q\geq0$. The same notation is used entrywise for matrices.
Since $\mathfrak c\subseteq\Delta^2$, its degree-two component is
$\mathfrak c^{(2)}=\bigoplus_{1\leq j<k\leq n}P[U_j,U_k]$.
We identify $\mathfrak c^{(2)}$ with the module $\Omega^2_{P/K}$ of
polynomial differential two-forms by $[U_j,U_k]\mapsto\mathrm dt_j\wedge
\mathrm dt_k$ for $1\leq j<k\leq n$.

The following lemma is a consequence of \cite[Proposition~1]{UmirbaevWild}.
We give a direct elementary proof.

\begin{lemma}\label{tr:obstruction}
Let $m\geq1$ and $H\in\GL_m(\mathcal F)$ satisfy
$H\equiv I_m\pmod{\mathfrak c}$. Then
$(\tr(H-I_m))^{(2)}=0$.
\end{lemma}

\begin{proof}
Let $s$ be an indeterminate and let $V$ be the free $P[s]$-module with
basis $w_0,w_1,\ldots$. Define $P[s]$-linear endomorphisms $L,S$ by
$L(w_0)=0$, $L(w_{a+1})=w_a$ and $S(w_a)=w_{a+1}$ for $a\geq0$.
Then $LS=1$ and $SL=1-E_{00}$, where $E_{00}$ is the projection onto
$P[s]w_0$ along the span of $w_a$, $a\geq1$.

Fix $1\leq j<k\leq n$. Let
$\theta:\mathcal F\to\operatorname{End}_{P[s]}(V)$ be the $P$-algebra
homomorphism mapping $U_j$ to $sL$, $U_k$ to $sS$ and $U_i$ to zero for
$i\notin\{j,k\}$. Since $[L,S]=E_{00}$, each element of
$\theta(\mathfrak c)$ has a matrix with only finitely many nonzero entries,
all divisible by $s^2$. Indeed, $\mathfrak c$ is generated by the
commutators of the $U_i$, and multiplying $E_{00}$ on either side by
words in $L,S$ produces matrices with finite support.

Since $H^{-1}\equiv I_m\pmod{\mathfrak c}$, there exists $N\geq0$ such that
both $\theta(H)-I_m$ and $\theta(H^{-1})-I_m$, viewed on $V^m$, have
support in the block corresponding to the first $N+1$ basis elements
in each summand. The restrictions of $\theta(H)$ and $\theta(H^{-1})$
to this finite free $P[s]$-module are inverse matrices. Denote the former
by $A$. Since $A\equiv I_{m(N+1)}\pmod{s^2P[s]}$, its determinant is a
unit of $P[s]$ with value one at $s=0$. Thus $\det A=1$.
Modulo $s^3P[s]$, the determinant equals $1+\tr(A-I_{m(N+1)})$.
The coefficient of $s^2$ in this trace is the coefficient of $[U_j,U_k]$
in $(\tr(H-I_m))^{(2)}$, by the definition of $\theta$ and
$\tr(E_{00})=1$. It is zero. This holds for every $j<k$.
\end{proof}

For the relative $K_1$ approach to the trace, see
\cite[Section~4]{MiasnikovShestakov}.

Let $m\geq3$ and let $X$ be an $m\times m$ matrix over $\mathcal F$ whose
image $\overline X$ modulo $\mathfrak c$ is invertible. Since
$\det\overline X\in K^\times$, multiplication by an invertible constant
diagonal matrix reduces $\overline X$ to a matrix of determinant one.
By \cite[Corollary~6.7]{Suslin}, the latter is a product of elementary
matrices over $P[u_1,\ldots,u_n]$. Lifting their entries to $\mathcal F$
and restoring the constant diagonal factor, we obtain
$B\in\GL_m(\mathcal F)$ with $B\equiv X\pmod{\mathfrak c}$.
Define
\[
 \mathcal T(X)=(\tr(XB^{-1}-I_m))^{(2)}\in\mathfrak c^{(2)}.
\]

\begin{proposition}\label{tr:matrix-trace}
The value $\mathcal T(X)$ is independent of the choice of $B$. For
matrices $X,Y$ of the same size $m\geq3$ with invertible images modulo
$\mathfrak c$, the following assertions hold:
\begin{enumerate}
\item[(i)] $\mathcal T(XY)=\mathcal T(X)+\mathcal T(Y)$.
\item[(ii)] If $X$ is invertible over $\mathcal F$, then $\mathcal T(X)=0$.
\item[(iii)] If $X\equiv Y\pmod{\Delta^3}$ and $X\equiv Y\pmod{\mathfrak c}$,
then $\mathcal T(X)=\mathcal T(Y)$.
\item[(iv)] For $q\geq1$, $\mathcal T(\operatorname{diag}(X,I_q))=\mathcal T(X)$.
\item[(v)] If $\theta$ is a $K$-algebra endomorphism of $\mathcal F$ with
$\theta(P)\subseteq P$ and $\theta(\Delta)\subseteq\Delta$, then
$\mathcal T(\theta(X))=(\theta(\mathcal T(X)))^{(2)}$.
\end{enumerate}
\end{proposition}

\begin{proof}
Let $B,B'$ be invertible matrices congruent to $X$ modulo $\mathfrak c$.
Then $XB'^{-1}=(XB^{-1})(BB'^{-1})$, and both factors on the right are
congruent to $I_m$ modulo $\mathfrak c\subseteq\Delta^2$.
Taking degree-two components after subtracting $I_m$ from each factor and applying
Lemma~\ref{tr:obstruction} to $BB'^{-1}$, we obtain
$(\tr(XB'^{-1}-I_m))^{(2)}=(\tr(XB^{-1}-I_m))^{(2)}$.

\noindent\textit{(i)}.
Let $B,C_0\in\GL_m(\mathcal F)$ be congruent to $X,Y$ modulo
$\mathfrak c$, respectively. Then $BC_0\equiv XY\pmod{\mathfrak c}$ and
\[
 XY(BC_0)^{-1}=(XB^{-1})B(YC_0^{-1})B^{-1}.
\]
Write $Q=YC_0^{-1}-I_m$. Since the entries of $Q$ belong to $\Delta^2$,
$(BQB^{-1})^{(2)}=B^{(0)}Q^{(2)}(B^{(0)})^{-1}$.
The entries of $B^{(0)}$ and $(B^{(0)})^{-1}$ belong to the central
ring $P$, so the trace of this degree-two matrix equals $\tr(Q^{(2)})$.
Both $XB^{-1}-I_m$ and $BQB^{-1}$ have entries in $\Delta^2$.
Taking degree-two components in the displayed identity proves (i).

\noindent\textit{(ii)--(iv)}.
For (ii), choose $B=X$. In (iii), use the same matrix $B$ for $X$ and
$Y$; the entries of $(X-Y)B^{-1}$ belong to $\Delta^3$. For (iv), use
$\operatorname{diag}(B,I_q)$ for $\operatorname{diag}(X,I_q)$.

\noindent\textit{(v)}.
Since $\theta(\mathfrak c)\subseteq\mathfrak c$, the matrix $\theta(B)$
is invertible and congruent to $\theta(X)$ modulo $\mathfrak c$.
The entries of $XB^{-1}-I_m$ belong to $\Delta^2$. Since
$\theta(\Delta^3)\subseteq\Delta^3$, we obtain
\[
 (\tr(\theta(X)\theta(B)^{-1}-I_m))^{(2)}
 =\bigl(\theta((\tr(XB^{-1}-I_m))^{(2)})\bigr)^{(2)}.
\]
\end{proof}

Let $\epsilon:F_n\to P$ and $\varrho:F_n\to\mathcal F$ be the
homomorphisms determined by $\epsilon(x_i)=t_i$ and
$\varrho(x_i)=t_i+U_i$ for $1\leq i\leq n$. For $h\in F_n$, define
$D(h)\in\mathcal F^n$ by the equality
\[
 \varrho(h)=\epsilon(h)+(U_1,\ldots,U_n)D(h).
\]
The column $D(h)$ is uniquely determined by the decomposition of every
nonempty word in the $U_i$ into its first letter and the remaining word.
Thus $D$ is $K$-linear, $D(x_i)=e_i$ and
\begin{equation}\label{tr:product-rule}
 D(hk)=D(h)\varrho(k)+\epsilon(h)D(k),\qquad h,k\in F_n.
\end{equation}
Indeed, expanding $\varrho(h)\varrho(k)-\epsilon(h)\epsilon(k)$ and
using the centrality of $\epsilon(h)$ gives the asserted equality by
uniqueness. Write $D_i(h)$ for the $i$-th entry of $D(h)$.

Modulo $\mathfrak c$, the product formula for $D$ becomes the product
formula for $\nu$ from Section~2 after the substitutions $\ell_i=t_i$
and $r_i=t_i+u_i$. Since both columns take $x_i$ to $e_i$, we obtain
\[
 D(h)\pmod{\mathfrak c}=\nu(h+C^2)\big|_{\ell=t,\,r=t+u}.
\]
In particular, $D(C^2)\subseteq\mathfrak c^n$.
Reducing the product formula modulo $\Delta$ gives the ordinary rule
for partial derivatives of $\epsilon(h)$. Thus
$D_i(h)^{(0)}=\partial\epsilon(h)/\partial t_i$ for $1\leq i\leq n$.
Since $\epsilon(C)=0$ and $\varrho(C)\subseteq\mathfrak c\subseteq\Delta^2$,
we obtain $D(C)\subseteq\Delta^n$. For $h,k\in C$,
$D(hk)=D(h)\varrho(k)\in(\Delta^3)^n$. Therefore,
$D(C^2)\subseteq(\Delta^3)^n$.

For an endomorphism $f$ of $F_n$, let $X_f$ be the matrix with columns
$D(f(x_i))$, $1\leq i\leq n$. Define a $K$-algebra endomorphism
$\widehat f$ of $\mathcal F$ by
\[
 \widehat f(t_i)=\epsilon(f(x_i)),\qquad
 \widehat f(U_i)=\varrho(f(x_i))-\epsilon(f(x_i)),\qquad 1\leq i\leq n.
\]
The images of the $t_i$ belong to the central ring $P$, and the images
of the $U_i$ belong to $\Delta$. On the generators of $F_n$, and hence
on all of $F_n$, we obtain $\widehat f\circ\epsilon=\epsilon\circ f$ and
$\widehat f\circ\varrho=\varrho\circ f$, with $P$ identified with its
subring in $\mathcal F$.
These identities imply $\widehat{fg}=\widehat f\widehat g$ for
endomorphisms $f,g$ of $F_n$. Applying $\widehat f$ to the first-letter
decomposition of $\varrho(h)$ and using
$(\widehat f(U_1),\ldots,\widehat f(U_n))=(U_1,\ldots,U_n)X_f$, we obtain
\[
 \varrho(f(h))=\epsilon(f(h))+(U_1,\ldots,U_n)X_f\widehat f(D(h)).
\]
By uniqueness, $D(f(h))=X_f\widehat f(D(h))$ for every $h\in F_n$.
Applying this equality
to $h=g(x_i)$ for $1\leq i\leq n$, we obtain the chain rule
\begin{equation}\label{tr:chain}
 X_{fg}=X_f\widehat f(X_g).
\end{equation}

For $\alpha\in\Aut(M_n)$, choose an endomorphism $f$ of $F_n$ inducing
$\alpha$. The image of $X_f$ modulo $\mathfrak c$ is
$M_\alpha|_{\ell=t,\,r=t+u}$ and is invertible by the chain rule for
$M_\alpha$. Define $\Omega_R(\alpha)=\mathcal T(X_f)$, identified with
an element of $\Omega^2_{P/K}$. If $g$ also induces $\alpha$, then
$f(x_i)-g(x_i)\in C^2$ for every $i$. Since
$D(C^2)\subseteq(\Delta^3)^n\cap\mathfrak c^n$,
Proposition~\ref{tr:matrix-trace}(iii) implies that
$\mathcal T(X_f)=\mathcal T(X_g)$. Thus $\Omega_R(\alpha)$ is well defined.

Let $\iota$ be the word-reversal anti-automorphism of $M_n$, fixing
$b_i$ for every $i$. It is induced by word reversal on $F_n$, which
maps $C^2$ onto itself. Conjugation by $\iota$ maps automorphisms to
automorphisms and does not change their induced maps on $P$. Define
\[
 \Omega_L(\alpha)=-\Omega_R(\iota\alpha\iota),\qquad
 \mu=\Omega_R+\Omega_L,\qquad \omega=-\Omega_L,\qquad \Psi=(\mu,\omega).
\]

Let $\alpha,\beta\in\Aut(M_n)$ and let $f,h$ be endomorphisms of $F_n$
inducing $\alpha,\beta$, respectively. Write $g_i=\bar\alpha(t_i)$
for $1\leq i\leq n$. The degree-one component of $\widehat f(U_i)$ is
$\sum_{a=1}^n(\partial g_i/\partial t_a)U_a$, by the first-letter
decomposition and the formula for $D(f(x_i))^{(0)}$. The degree-two
component of $\widehat f([U_i,U_j])$ is therefore identified with
$\mathrm dg_i\wedge\mathrm dg_j$ for $i\ne j$. Since
$\widehat f(t_i)=g_i$, the map $a\mapsto(\widehat f(a))^{(2)}$ on
$\mathfrak c^{(2)}$ corresponds to $g^*$ under the identification with
$\Omega^2_{P/K}$, where $g=\bar\alpha$.
By \eqref{tr:chain} and Proposition~\ref{tr:matrix-trace}(i),(v),
\[
 \Omega_R(\alpha\beta)=\Omega_R(\alpha)+g^*\Omega_R(\beta).
\]
Since $g=\operatorname{id}$ when $\alpha\in G$, the restriction of
$\Omega_R$ to $G$ is additive. Applying the same equality to
$\alpha\alpha^{-1}$ and $\alpha\varphi\alpha^{-1}$, with $\varphi\in G$,
we obtain $\Omega_R(\alpha\varphi\alpha^{-1})=g^*\Omega_R(\varphi)$.
Since $\iota$ induces the identity on $P$, both assertions also hold
for $\Omega_L$, and hence for $\mu,\omega$.

\begin{proposition}\label{tr:one-row}
Let $C_i(h)$ be the IA automorphism mapping $b_i$ to $b_i+h$ for
$h\in J$ and fixing the other generators, and let $\widetilde h\in C$
represent $h$. Then $\Omega_R(C_i(h))=D_i(\widetilde h)^{(2)}$ under
the identification of $\mathfrak c^{(2)}$ with $\Omega^2_{P/K}$.
In particular, for pairwise distinct $i,j,k\in\{1,\ldots,n\}$ and
$p\in R_n$,
\begin{equation}\label{tr:coefficient-evaluation}
 \begin{aligned}
 \Omega_R(\alpha_{i;jk}(p))
 &=\frac{\partial p}{\partial\ell_i}(t,t)\,\mathrm dt_j\wedge\mathrm dt_k,\\
 \Omega_L(\alpha_{i;jk}(p))
 &=\frac{\partial p}{\partial r_i}(t,t)\,\mathrm dt_j\wedge\mathrm dt_k.
 \end{aligned}
\end{equation}
Here $(t,t)$ denotes evaluation at $\ell_a=r_a=t_a$ for $1\leq a\leq n$.
\end{proposition}

\begin{proof}
Choose the lift of $C_i(h)$ mapping $x_i$ to $x_i+\widetilde h$ and
fixing the other generators. Its matrix is
$X=I_n+D(\widetilde h)e_i^{\mathsf T}$.
Since the image of $X$ modulo $\mathfrak c$ is invertible, its
determinant $1+D_i(\widetilde h)\pmod{\mathfrak c}$ belongs to $K^\times$.
Since $D(\widetilde h)\in\Delta^n$, this constant is one. Thus
$D_i(\widetilde h)\in\mathfrak c$. Let
$w=D(\widetilde h)-D_i(\widetilde h)e_i$ and $B=I_n+we_i^{\mathsf T}$.
Since $w_i=0$, the inverse of $B$ is $I_n-we_i^{\mathsf T}$ and
$B\equiv X\pmod{\mathfrak c}$. In fact,
$XB^{-1}=I_n+D_i(\widetilde h)E_{ii}$. The first assertion follows.

For $a,b\in M_n$ and pairwise distinct $i,j,k$, the element
$h=a[b_j,b_k]b$ determines an IA Chein automorphism by Lemma~\ref{alg:chein}.
Choose lifts $\widetilde a,\widetilde b\in F_n$ of $a,b$.
Since $D_i([x_j,x_k])=0$, $\epsilon([x_j,x_k])=0$ and
$\varrho([x_j,x_k])=[U_j,U_k]$, the product formula yields
\[
 D_i(\widetilde a[x_j,x_k]\widetilde b)
 =D_i(\widetilde a)[U_j,U_k]\varrho(\widetilde b).
\]
Taking the degree-two component, we obtain
$\Omega_R(C_i(h))=(\partial\bar a/\partial t_i)\bar b\,\mathrm dt_j\wedge\mathrm dt_k$.
Since $\iota(h)=-\iota(b)[b_j,b_k]\iota(a)$, the definition of
$\Omega_L$ yields
$\Omega_L(C_i(h))=\bar a(\partial\bar b/\partial t_i)\,\mathrm dt_j\wedge\mathrm dt_k$.
These are the asserted formulas for $p=\bar a(\ell)\bar b(r)$.
Every polynomial $p\in R_n$ is a sum of such products. By additivity in $p$ of $\alpha_{i;jk}(p)$ and of the two traces, we
obtain \eqref{tr:coefficient-evaluation} for arbitrary $p\in R_n$.
\end{proof}

For $1\leq j<k\leq n$ and $\varphi_V\in U_{jk}$, where
$V\in R_n^n$ and $V_j=V_k=0$, we obtain
\begin{equation}\label{tr:fixed-commutator}
 \begin{aligned}
 \mu(\varphi_V)&=\left(\sum_{i\notin\{j,k\}}
 \frac{\partial}{\partial t_i}V_i(t,t)\right)\mathrm dt_j\wedge\mathrm dt_k,\\
 \omega(\varphi_V)&=-\left(\sum_{i\notin\{j,k\}}
 \frac{\partial V_i}{\partial r_i}(t,t)\right)\mathrm dt_j\wedge\mathrm dt_k.
 \end{aligned}
\end{equation}
For pairwise distinct $i,j,k$ and $p\in P$, the substitutions
$\alpha_{i;jk}(p(\ell))$ and $\alpha_{i;jk}(-d_i p(\ell))$ have trace pairs
\[
 \begin{aligned}
 \Psi(\alpha_{i;jk}(p(\ell)))
 &=\left(\frac{\partial p}{\partial t_i}\,\mathrm dt_j\wedge\mathrm dt_k,0\right),\\
 \Psi(\alpha_{i;jk}(-d_i p(\ell)))
 &=(0,-p\,\mathrm dt_j\wedge\mathrm dt_k).
 \end{aligned}
\]
If $a\in M_n$ satisfies $\bar a=p$, these automorphisms are
$C_i(a[b_j,b_k])$ and $C_i(a[[b_j,b_k],b_i])$, respectively. Since $n\geq3$, for each pair
$j<k$ there exists $i\notin\{j,k\}$. The second formula and the
additivity of $\Psi$ imply
$\{0\}\oplus\Omega^2_{P/K}\subseteq\operatorname{im}\Psi$. In particular,
$\omega$, $\Omega_R$ and $\Omega_L$ are surjective over every field.

For $I\subseteq\{1,\ldots,n\}$, let $G_I$ be the subgroup of $G$
fixing each $b_i$ with $i\in I$.

\begin{proposition}\label{tr:stabilizers}
If $n-|I|\geq4$, or if $n-|I|\geq3$ and $\operatorname{char}K\ne2$,
then
\[
 \Psi(G_I)=\Omega^2_{P/K}\oplus\Omega^2_{P/K}.
\]
\end{proposition}
\begin{proof}
Write $\eta_{jk}=\mathrm dt_j\wedge\mathrm dt_k$ for $j\ne k$ and
$V=\{\xi:(\xi,0)\in\Psi(G_I)\}$. Congruences below are taken modulo
the additive subgroup $V$ of $\Omega^2_{P/K}$.
By Proposition~\ref{tr:one-row}, for distinct $v,u,k$ with $v\notin I$ and
$H\in P$, $(\partial_vH)\eta_{uk}\in V$.
Suppose also that $u\notin I$. If $f\in P$ is independent of $t_u$,
the elementary automorphism $g$ mapping $t_u$ to $t_u+f$ lifts to an elementary automorphism fixing the generators
indexed by $I$. Hence $g^*V=V$ by equivariance. Applying $g^*$ to the
preceding inclusion with $(g^{-1})^*H$ in place of $H$ and using the chain
rule, we obtain
\[
 (\partial_vH-(\partial_v f)\partial_uH)
 (\mathrm dt_u+\mathrm df)\wedge\mathrm dt_k\in V.
\]
With $f=t_v$, the terms $(\partial_vH)\eta_{uk}$ and
$(\partial_uH)\eta_{vk}$ already belong to $V$. Thus
\begin{equation}\label{tr:shear-transfer}
 (\partial_vH)\eta_{vk}\equiv(\partial_uH)\eta_{uk}.
\end{equation}

Fix $j\ne k$. If there are distinct $u,v$ outside $I\cup\{j,k\}$,
use $f=t_jt_v$ in the first display. The terms
$(\partial_vH)\eta_{uk}$, $-\partial_u(t_j^2H)\eta_{vk}$ and
$-\partial_u(t_jt_vH)\eta_{jk}$ belong to $V$.
Since $\partial_v(t_vH)\eta_{jk}\in V$, we obtain
\[
 0\equiv\partial_v(t_jH)\eta_{vk}
       -\partial_u(t_jH)\eta_{uk}-H\eta_{jk}.
\]
The first two terms cancel by equation~\eqref{tr:shear-transfer}.
Therefore, $H\eta_{jk}\in V$.

If the preceding choice is impossible under the hypotheses, exactly
three indices are outside $I$, including $j,k$, and
$\operatorname{char}K\ne2$. Choose the third such index for $u$, set
$v=j$ and take $f=t_j^2/2$. Expanding the first display and removing
$(\partial_jH)\eta_{uk}$ and $-\partial_u(t_j^2H)\eta_{jk}$ gives
\[
 0\equiv\partial_j(t_jH)\eta_{jk}
       -\partial_u(t_jH)\eta_{uk}-H\eta_{jk}.
\]
Again equation~\eqref{tr:shear-transfer} gives $H\eta_{jk}\in V$.
Finally, choose $s\notin I\cup\{j,k\}$. The trace pair of
$\alpha_{s;jk}(d_sH(\ell))$ is $(0,H\eta_{jk})$. By additivity, these
inclusions prove the assertion.
\end{proof}

\begin{proof}[Proof of Theorem~\ref{intro:trace}]
The additivity and equivariance of $\Psi$ were established above.
Suppose $\alpha\in\Aut(M_n)$ is induced by $f\in\Aut(F_n)$. By \eqref{tr:chain},
$X_f\widehat f(X_{f^{-1}})=I_n$. Applying $\widehat f$ to the chain rule
for $f^{-1}f$ and using $\widehat f\widehat{f^{-1}}=\operatorname{id}$,
we obtain $\widehat f(X_{f^{-1}})X_f=I_n$. Thus $X_f$ is invertible over
$\mathcal F$, and $\Omega_R(\alpha)=0$ by
Proposition~\ref{tr:matrix-trace}(ii). Conjugating $f$ by word reversal
on $F_n$ yields a lift of $\iota\alpha\iota$, so $\Omega_L(\alpha)=0$.
Every elementary automorphism of $M_n$ is induced by an elementary
automorphism of $F_n$. Therefore, all tame automorphisms lift.

For $m>n$, identify $P$ and $\mathcal F$ with their natural subalgebras
in rank $m$ and $\Omega^2_{P/K}$ with its image in the corresponding
module of two-forms. This last inclusion is injective by the polynomial
bases. Extending an endomorphism $f$ by fixing $x_{n+1},\ldots,x_m$
appends an identity block $I_{m-n}$ to $X_f$. An invertible matrix $B$
congruent to $X_f$ modulo $\mathfrak c$ remains invertible and satisfies
the same congruence in rank $m$. By Proposition~\ref{tr:matrix-trace}(iv)
and the definition of $\Omega_R$, its value is unchanged under extension.
Word reversal commutes with extension, so the same holds for $\Omega_L$.
Thus $\Psi=(\Omega_R+\Omega_L,-\Omega_L)$ commutes with adjoining
free generators. If $\Psi(\varphi)\ne0$, then the trace pair of every
extension of $\varphi$ fixing the additional generators is nonzero,
so no such extension is liftable or tame.
Finally, taking $I=\varnothing$ in Proposition~\ref{tr:stabilizers}
gives the surjectivity assertion.
\end{proof}

Let $N_T$ be the normal closure of $T\cap G$ in $G$.
Since $N_T\subseteq\ker\Psi$, the homomorphism $\omega$ induces a
surjective homomorphism from $G/N_T$ to the additive group of
$\Omega^2_{P/K}$. Under the hypotheses of Proposition~\ref{tr:stabilizers}
with $I=\varnothing$, $\Psi$ induces a surjective homomorphism from
$G/N_T$ to $\Omega^2_{P/K}\oplus\Omega^2_{P/K}$.
Since the additive group of $\Omega^2_{P/K}$ is not finitely generated
for any field $K$ and $n\geq3$, neither $G/N_T$ nor $G$ is finitely
generated or finitely normally generated inside itself.

\section{Stable tameness}\label{assoc:stable}

When extending the rank, we identify $M_n$, its commutator ideal and its
coefficient rings with their natural images on the original generators.
Write $J(M_m)$ for the commutator ideal of $M_m$ whenever the rank must
be specified.

For $1\leq j<k\leq n$, write
$L_{jk}=\{V\in R_n^n:V_j=V_k=0,\ \varphi_V\in T\}$.
By the composition and inverse formulas for the elements of $U_{jk}$,
$L_{jk}$ is an additive subgroup of $R_n^n$. For columns over $R_m$ of
length $m$ in an enlarged rank $m$, the notation $L_{jk}$ refers to
the corresponding subgroup in that rank.

\begin{lemma}\label{lem:difference}
Suppose that $n\geq5$, or that $n=4$ and $\operatorname{char}K\ne3$.
Let $1\leq j<k\leq n$, $i\notin\{j,k\}$ and $h\in R_n$. Then:
\begin{enumerate}
\item[(i)] $d_the_i\in L_{jk}$ for $t\ne i$.
\item[(ii)] $h(d_ie_i-d_te_t)\in L_{jk}$ for $t\notin\{i,j,k\}$.
\item[(iii)] $\mathfrak d^2e_i\subseteq L_{jk}$.
\end{enumerate}
Here $i,t\in\{1,\ldots,n\}$.
In rank four, part~\textup{(i)} with $t\in\{j,k\}$ also holds in
characteristic three.
\end{lemma}

\begin{proof}
\noindent\textit{(i)}.
For the corresponding calculation in the Lie case, see
\cite[Theorem~1, Case~1]{UmirbaevLieI}.
First suppose that $n\geq5$ or $t\in\{j,k\}$. By additivity of $L_{jk}$,
it suffices to consider $h=h_1h_2$ with $h_1\in K[\ell_i,r_i]$ and $h_2$
independent of $\ell_i,r_i$. Choose $u\in\{1,\ldots,n\}\setminus\{i,j,k,t\}$. The automorphisms $\alpha_{u;jk}(h_1)$ and
$\alpha_{i;ut}(h_2)$ are elementary: $h_1[b_j,b_k]$ is independent of $b_u$ and
$h_2[b_u,b_t]$ is independent of $b_i$. Their Jacobian matrices are $I_n+X$
and $I_n+Y$, respectively, where
$X=-h_1v_{jk}e_u^{\mathsf T}$ and $Y=-h_2v_{ut}e_i^{\mathsf T}$.
Since $X^2=Y^2=YX=0$ and $XY=d_thv_{jk}e_i^{\mathsf T}$, we obtain
\[
 (I_n+Y)(I_n+X)(I_n-Y)(I_n-X)
 =I_n-XY=I_n-d_thv_{jk}e_i^{\mathsf T}.
\]
By Lemma~\ref{lem:matrixmodel}, the corresponding commutator of
elementary automorphisms is $\alpha_{i;jk}(d_th)$. Thus $d_the_i\in L_{jk}$.

Now let $n=4$ and let $t$ be the index distinct from $i,j,k$.
By permutation, take $(i,j,k,t)=(1,2,3,4)$.
Write $c_{ab}=[b_a,b_b]$ for $a\ne b$. Conjugate the tame map
$C_1(h^{\beta^{-1}}d_2c_{23})$ by the linear automorphism $\beta$
mapping $b_2$ to $b_2+b_4$ and fixing the other generators.
The conjugate is $C_1(h(d_2+d_4)(c_{23}+c_{43}))$.
By the first case, $C_1(hd_2c_{23})$ and $C_1(hd_4c_{43})$ are tame.
Composing with their inverses, we obtain $C_1(h(d_4c_{23}+d_2c_{43}))\in T$.
Similarly, using $b_3\mapsto b_3+b_4$, we obtain
$C_1(h(d_4c_{23}+d_3c_{24}))\in T$. By the Jacobi identity,
$d_2c_{43}+d_3c_{24}=d_4c_{23}$. The product of these two automorphisms
is $C_1(3hd_4c_{23})$. Applying this calculation to $h/3$ proves the assertion.

\medskip\noindent
\textit{(ii)}.
Let $\beta$ be the elementary automorphism mapping $b_t$ to $b_t+f$
and fixing the other generators, where $t\notin\{i,j,k\}$ and $f$ is
independent of $b_t$. Write $H=\nu_i(f)$. Since $\nu_t(f)=0$,
$M_\beta=I_n+\nu(f)e_t^{\mathsf T}$ and
$M_\beta^{-1}=I_n-\nu(f)e_t^{\mathsf T}$. Moreover, $\beta$ fixes
$b_j,b_k$, so $v_{jk}^\beta=v_{jk}$ and $M_\beta v_{jk}=v_{jk}$.
By equation~\eqref{eq:conjugation}, the Jacobian matrix of
$\beta\alpha_{i;jk}(a)\beta^{-1}$ is
$I_n-a^\beta v_{jk}(e_i-He_t)^{\mathsf T}$. Hence, for $a\in R_n$,
\begin{equation}\label{eq:coefficient-conjugation}
 \beta\alpha_{i;jk}(a)\beta^{-1}=\varphi_{a^\beta(e_i-He_t)}.
\end{equation}
In particular, if $ae_i\in L_{jk}$, then $a^\beta(e_i-He_t)\in L_{jk}$.
For $f=\lambda b_i$, where $\lambda\in K$, we have $H=\lambda$.
Take $f=b_i$. By (i), $d_th^{\beta^{-1}}e_i\in L_{jk}$. Applying
the preceding inclusion with $a=d_th^{\beta^{-1}}$, we obtain
$(d_t+d_i)h(e_i-e_t)\in L_{jk}$. By (i), $d_the_i,d_ihe_t\in L_{jk}$.
Subtracting the former column and adding the latter, we obtain
$h(d_ie_i-d_te_t)\in L_{jk}$.

\medskip\noindent
\textit{(iii)}.
Choose $t\in\{1,\ldots,n\}\setminus\{i,j,k\}$. By (i) and (ii),
$d_ih(d_ie_i-d_te_t)+d_id_the_t=d_i^2he_i\in L_{jk}$.
For $1\leq u,v\leq n$ with $(u,v)\ne(i,i)$, by (i) we obtain
$d_ud_vhe_i\in L_{jk}$. Since the products $d_ud_v$ generate
$\mathfrak d^2$ over $R_n$, the assertion follows.
\end{proof}

\begin{proposition}\label{end:spare-coordinate}
Suppose that $n\geq5$, or that $n=4$ and $\operatorname{char}K\ne3$.
Let $i,s,j,k$ be pairwise distinct with $j<k$, and let $g\in K[r]$ be
independent of $r_s$. Then
\[
 ge_i-r_s\frac{\partial g}{\partial r_i}e_s\in L_{jk}.
\]
\end{proposition}
\begin{proof}
Choose $f\in M_n$, independent of $b_s$, with $\bar f(r)=g$.
Let $\beta$ be the elementary automorphism mapping $b_s$ to $b_s+f$
and fixing the other generators, and write $H=\nu_i(f)$.
Since $\alpha_{i;jk}(r_s)$ is elementary, by
equation~\eqref{eq:coefficient-conjugation} we obtain
$(r_s+g)(e_i-He_s)\in L_{jk}$. The columns $r_se_i$ and $gHe_s$
correspond to elementary automorphisms. Subtracting the former and
adding the latter, we obtain $ge_i-r_sHe_s\in L_{jk}$.
By the product formula for $\nu$, $H(r,r)=\partial g/\partial r_i$.
Since $H$ is independent of $\ell_s,r_s$, we have
$H-\partial g/\partial r_i\in(d_t:t\ne s)R_n$. By
Lemma~\ref{lem:difference}(i), $r_s(H-\partial g/\partial r_i)e_s\in L_{jk}$.
Adding this column, we obtain the asserted inclusion.
\end{proof}

Under the hypotheses of Proposition~\ref{end:spare-coordinate}, let
$p\in R_n$ be independent of $\ell_s,r_s$ and write
$p_0=p(r,r)$, $A=(\partial p/\partial\ell_i)(r,r)$ and
$B=(\partial p/\partial r_i)(r,r)$. Since $\partial p_0/\partial r_i=A+B$, expanding $p(r+d,r)$ modulo
$\mathfrak d^2$ and applying Lemma~\ref{lem:difference}(i)--(iii)
and Proposition~\ref{end:spare-coordinate}, we obtain
\begin{equation}\label{eq:spare-congruence}
 pe_i\equiv (p_0+d_iA)e_i
 \equiv\bigl(r_s(A+B)+d_sA\bigr)e_s
 =(\ell_sA+r_sB)e_s\pmod{L_{jk}}.
\end{equation}

\begin{proposition}\label{prop:completion}
Let $n\geq4$ and let $z=b_{n+1}$ be an additional free generator.
For every $\varphi\in G$, there exists $\tau\in\TAut(M_{n+1})$ such that
$\tau|_{M_n}=\varphi$ and $\tau(z)=z+zu+vz$, where $u,v\in J$.
\end{proposition}

\begin{proof}
Let $\tau_1,\tau_2$ be automorphisms of $M_{n+1}$ with
$\tau_a|_{M_n}=\varphi_a\in\Aut(M_n)$ and $\tau_a(z)=z+zu_a+v_az$,
where $u_a,v_a\in J$ for $a=1,2$.
Since $\varphi_1(J)=J$ and $J(M_{n+1})^2=0$, we obtain
$(\tau_1\tau_2)(z)=z+z(u_1+\varphi_1(u_2))+(v_1+\varphi_1(v_2))z$.
Moreover, $(\tau_1\tau_2)|_{M_n}=\varphi_1\varphi_2$.
By Theorem~\ref{thm:generation} and Lemma~\ref{alg:chein}, it suffices
to construct the required tame extensions for
the automorphisms from $\mathscr S_n$ and the automorphisms
$\alpha_{i;jk}(p)$, where $1\leq j<k\leq n$, $i\notin\{j,k\}$ and
$p\in R_n$. Both families are closed under taking inverses. The elements
of $\mathscr S_n$ extend to elementary automorphisms fixing $z$.

Let $\alpha=\alpha_{i;jk}(p)$, $c=[b_j,b_k]$,
$A=(\partial p/\partial\ell_i)(r,r)$ and $B=(\partial p/\partial r_i)(r,r)$.
By equation~\eqref{eq:spare-congruence} in rank $n+1$ with $s=n+1$,
$pe_i-(\ell_{n+1}A+r_{n+1}B)e_{n+1}\in L_{jk}$.
The corresponding tame automorphism $\tau$ restricts to $\alpha$ on $M_n$
and satisfies $\tau(z)=z-z(Ac)-(Bc)z$.
\end{proof}

Let $n\geq4$ and let $\eta$ be an automorphism of $M_{n+1}$ fixing $M_n$
pointwise and mapping $z=b_{n+1}$ to $z+zu+vz$, where $u,v\in J(M_n)$.
If $\Psi(\eta)=0$, then $\eta$ is tame. Indeed, write
$u=\sum_{1\leq j<k\leq n}p_{jk}[b_j,b_k]$ and
$v=\sum_{1\leq j<k\leq n}q_{jk}[b_j,b_k]$, with $p_{jk},q_{jk}\in R_n$.
By Lemma~\ref{alg:chein},
\[
 \eta=\prod_{1\leq j<k\leq n}
 \alpha_{n+1;jk}(\ell_{n+1}p_{jk}+r_{n+1}q_{jk}).
\]
By Proposition~\ref{tr:one-row},
\[
 \begin{aligned}
 \Omega_R(\eta)&=\sum_{1\leq j<k\leq n}p_{jk}(t,t)\,\mathrm dt_j\wedge\mathrm dt_k,\\
 \Omega_L(\eta)&=\sum_{1\leq j<k\leq n}q_{jk}(t,t)\,\mathrm dt_j\wedge\mathrm dt_k.
 \end{aligned}
\]
Since both traces vanish and the forms $\mathrm dt_j\wedge\mathrm dt_k$,
$1\leq j<k\leq n$, are linearly independent over the polynomial ring,
$p_{jk},q_{jk}\in\mathfrak d$ for every $j<k$. Thus
$\ell_{n+1}p_{jk}+r_{n+1}q_{jk}\in(d_1,\ldots,d_n)R_{n+1}$.
By Lemma~\ref{lem:difference}(i) in rank $n+1$, every factor in the
expression for $\eta$ is tame. Hence $\eta\in\TAut(M_{n+1})$.

For the corresponding stable tameness criterion in the Lie case, see
\cite[Corollary~1.6]{MiasnikovShestakov}.

\begin{proof}[Proof of Theorem~\ref{thm:stable}]
Let $\varphi\in G$. Since every elementary automorphism lifts to a free
associative automorphism, (i) implies (ii). By Theorem~\ref{intro:trace},
(ii) implies (iii).

Suppose that $\Psi(\varphi)=0$.
First let $n\geq4$ and denote by $\varphi^+$ the extension of $\varphi$
to $M_{n+1}$ fixing $z=b_{n+1}$. By Proposition~\ref{prop:completion},
choose $\tau\in\TAut(M_{n+1})$ with $\tau|_{M_n}=\varphi$ and
$\tau(z)=z+zu+vz$, where $u,v\in J$. Then $\tau$ is IA, and
$\eta=\tau(\varphi^+)^{-1}$ fixes $M_n$ pointwise and maps $z$ to
$z+zu+vz$. By Theorem~\ref{intro:trace},
$\Psi(\eta)=\Psi(\tau)-\Psi(\varphi^+)=0$.

By the observation preceding the proof, $\eta$ is tame. Hence
$\varphi^+=\eta^{-1}\tau$ is tame.

Finally, let $n=3$. Extend $\varphi$ to $M_4$ fixing $b_4$. By
Theorem~\ref{intro:trace}, both traces of the resulting automorphism
vanish. By the case $n=4$, its extension to $M_5$ fixing $b_5$ is tame.
\end{proof}

\section{Chein and inner automorphisms}\label{end:families}

Write $c=[b_2,b_3]$.

\begin{theorem}\label{end:homogeneous-families}
Let $n\geq3$. For $m\geq1$ and $q\geq0$, define
$A_m=C_1(b_1^mc)$ and $B_q=C_1(b_1^q[c,b_1])$, respectively. These are
homogeneous IA Chein automorphisms of degrees $m+2$ and $q+3$.
Writing $\eta=\mathrm dt_2\wedge\mathrm dt_3$, their traces are
\[
 \Psi(A_m)=(mt_1^{m-1}\eta,0),\qquad
 \Psi(B_q)=(0,-t_1^q\eta).
\]
The automorphism $A_m$ is stably tame if and only if $m1_K=0$, and
every $B_q$ is stably wild. Each family consists of pairwise distinct
automorphisms of unbounded degree.
\end{theorem}

\begin{proof}
Since $[c,b_1]=-d_1c$, we obtain $A_m=\alpha_{1;23}(\ell_1^m)$ and
$B_q=\alpha_{1;23}(-\ell_1^qd_1)$. By Proposition~\ref{tr:one-row},
their traces are the asserted ones. The stable tameness assertions
follow from Theorem~\ref{thm:stable}. Since $J$ is torsion-free over $R_n$ and $c\ne0$, the elements
$b_1^mc$ and $b_1^q[c,b_1]$ are nonzero and homogeneous of the stated
degrees. These degrees are strictly increasing within each family.
\end{proof}

Suppose that $n\geq5$, or that $n=4$ and $\operatorname{char}K\ne3$.
If $m1_K=0$, then Proposition~\ref{end:spare-coordinate}, applied to
$g=r_1^m$, $i=1$, $j=2$, $k=3$ and $s=4$, implies that
$\alpha_{1;23}(r_1^m)$ is tame. Word reversal and inversion give the
tameness of $A_m$. If $m1_K\ne0$, then $A_m$ is stably wild by
Theorem~\ref{end:homogeneous-families}. Thus the stable tameness
criterion for $A_m$ also characterizes its tameness in these ranks.

\begin{corollary}\label{end:rank-three-stabilization}
If $\operatorname{char}K\ne3$, every stably tame IA Chein automorphism
of $M_3$ becomes tame in $M_4$ after adjoining a generator which it fixes.
\end{corollary}
\begin{proof}
By permutation and Lemma~\ref{alg:chein}, it suffices to treat
$\varphi=\alpha_{1;23}(p)$ with $p\in R_3$. Since $\Psi(\varphi)=0$,
by Proposition~\ref{tr:one-row} both $(\partial p/\partial\ell_1)(r,r)$
and $(\partial p/\partial r_1)(r,r)$ vanish. By
equation~\eqref{eq:spare-congruence} in rank four with $s=4$,
$pe_1\in L_{23}$, so the extension of $\varphi$ to $M_4$ fixing $b_4$
is tame.
\end{proof}

\begin{proposition}\label{end:conjugate-series}
For every $m\geq1$, the map fixing $b_2,\ldots,b_n$ and mapping $b_1$ to
$b_1+[c,b_1+b_2^{m+1}]$ is a stably wild automorphism $\gamma_m$ of degree
$m+3$. These automorphisms are pairwise distinct tame conjugates of $B_0$.
\end{proposition}

\begin{proof}
Let $g_m=C_1(b_2^{m+1})$, an elementary automorphism. Since $g_m$ and
$B_0$ fix $c$ and $b_2$, by direct evaluation we obtain
$\gamma_m=g_m B_0g_m^{-1}$. Since $\bar g_m$ fixes $t_2,t_3$, by
Theorem~\ref{intro:trace} we obtain
$\Psi(\gamma_m)=\Psi(B_0)=(0,-\mathrm dt_2\wedge\mathrm dt_3)$.
Thus $\gamma_m$ is stably wild. Moreover,
$[c,b_2^{m+1}]=(r_2^{m+1}-\ell_2^{m+1})c\ne0$ by torsion-freeness
of $J$ over $R_n$. This term is homogeneous of degree $m+3>3$.
Thus $\gamma_m$ has degree $m+3$, and the automorphisms $\gamma_m$
are pairwise distinct.
\end{proof}

\begin{remark}
The order of multiplication in the associative Leibniz expansion
\[
 [c,b_2^{m+1}]=\sum_{a=0}^m b_2^a[c,b_2]b_2^{m-a}
\]
is essential. For example,
\[
 [c,b_2^2]-2b_2[c,b_2]=[[c,b_2],b_2]=d_2^2c\ne0.
\]
\end{remark}

\subsection{Inner automorphisms}

Since the image in $P$ of every unit of $M_n$ belongs to $P^\times=K^\times$,
every unit has the form $\lambda(1+m)$ with $\lambda\in K^\times$ and $m\in J$.
Since $J^2=0$, every such element is a unit. Thus every inner
automorphism is conjugation by $1+m$ for some $m\in J$. Denote this
automorphism by $\iota_m$. Since $(1+m)^{-1}=1-m$, we obtain
$\iota_m(b_i)=b_i+[m,b_i]$ for $1\leq i\leq n$.

For $m\in J$, choose $\widetilde m\in C$ representing $m$ and write
$s(m)=\varrho(\widetilde m)^{(2)}$, identified with an element of
$\Omega^2_{P/K}$. Since $\varrho(C^2)\subseteq\Delta^4$, the symbol
$s(m)$ is independent of the representative. For $a,b,f,g\in M_n$,
\[
 s(f[a,b]g)=\bar f\bar g\,\mathrm d\bar a\wedge\mathrm d\bar b.
\]
This follows from the degree-one formula for $\varrho$ in Section~4.
In particular, $s(p[b_j,b_k])=p(t,t)\,\mathrm dt_j\wedge\mathrm dt_k$
for $p\in R_n$ and $1\leq j<k\leq n$.
Since word reversal interchanges the left and right coefficients and
negates $[b_j,b_k]$, we obtain $s(\iota(m))=-s(m)$.

Write $m=\sum_{1\leq j<k\leq n}p_{jk}[b_j,b_k]$, with $p_{jk}\in R_n$.
Since the forms $\mathrm dt_j\wedge\mathrm dt_k$, $1\leq j<k\leq n$,
are linearly independent over $P$, the equality
$s(m)=\sum_{1\leq j<k\leq n}p_{jk}(t,t)\,\mathrm dt_j\wedge\mathrm dt_k=0$
is equivalent to $p_{jk}\in\mathfrak d$ for all $1\leq j<k\leq n$.
Write $[M_n,J]$ for the $K$-linear span of the commutators $[a,h]$,
where $a\in M_n$ and $h\in J$. Since $d_i h=[b_i,h]$ for every $h\in J$
and $1\leq i\leq n$, we obtain $\mathfrak dJ\subseteq[M_n,J]$.
Conversely, $[a,h]=(\bar a(\ell)-\bar a(r))h\in\mathfrak dJ$ for
$a\in M_n$ and $h\in J$. Therefore, $\ker s=\mathfrak dJ=[M_n,J]$.

For the corresponding result in the Lie case, see
\cite[Corollary~1.5]{MiasnikovShestakov}.

\begin{proposition}\label{extra:inner}
For every $m\in J$, $\mu(\iota_m)=0$ and $\omega(\iota_m)=-(n-1)s(m)$.
The following conditions are equivalent:
\begin{enumerate}
\item[(i)] $\iota_m$ is stably tame.
\item[(ii)] $\iota_m$ is stably liftable.
\item[(iii)] $(n-1)m\in[M_n,J]$.
\end{enumerate}
In particular, if $n-1\ne0$ in $K$, then $\iota_m$ is stably tame if
and only if $m\in[M_n,J]$. If $n-1=0$ in $K$, every inner automorphism
of $M_n$ is stably tame.
\end{proposition}

\begin{proof}
Choose a representative $\widetilde m\in C$ of $m$. Write $v=D(\widetilde m)$, $U=(U_1,\ldots,U_n)$ and
$a=\varrho(\widetilde m)$. Then $Uv=a\in\mathfrak c$ and $v\in\Delta^n$.
By equation~\eqref{tr:product-rule}, $D([\widetilde m,x_i])=vU_i-e_ia$
for $1\leq i\leq n$. The derivative matrix of the lift mapping $x_i$
to $x_i+[\widetilde m,x_i]$ is $X=I_n+vU-aI_n$. Since the entries of
$vU$ and $aI_n$ belong to $\Delta^2$, we obtain
\[
 X\equiv(I_n+vU)(I_n-aI_n)\pmod{\Delta^3}.
\]
Modulo $\mathfrak c$, $Uv=a=0$ and $(vU)^2=0$. Thus both factors on the
right have invertible commutative images, and their product has the
same commutative image as $X$. By direct multiplication, we obtain
\begin{align*}
 \begin{pmatrix}I_n&-v\\0&1\end{pmatrix}
 \begin{pmatrix}I_n&v\\-U&1\end{pmatrix}
 \begin{pmatrix}I_n&0\\U&1\end{pmatrix}
 &=\begin{pmatrix}I_n+vU&0\\0&1\end{pmatrix},\\[4pt]
 \begin{pmatrix}I_n&0\\U&1\end{pmatrix}
 \begin{pmatrix}I_n&v\\-U&1\end{pmatrix}
 \begin{pmatrix}I_n&-v\\0&1\end{pmatrix}
 &=\begin{pmatrix}I_n&0\\0&1+Uv\end{pmatrix}.
\end{align*}
The triangular block factors are invertible, so by
Proposition~\ref{tr:matrix-trace}(i),(ii),(iv), we obtain
$\mathcal T(I_n+vU)=\mathcal T(\diag(I_n,1+a))=a^{(2)}$, using $I_{n+1}$
in the definition of $\mathcal T$ in the last expression.
Similarly, $\mathcal T(I_n-aI_n)=-na^{(2)}$. By
Proposition~\ref{tr:matrix-trace}(i),(iii), we obtain
$\Omega_R(\iota_m)=-(n-1)s(m)$.
Since $\iota\iota_m\iota=\iota_{-\iota(m)}$ and $s(\iota(m))=-s(m)$,
the definition of $\Omega_L$ yields $\Omega_L(\iota_m)=(n-1)s(m)$.
Therefore, $\mu(\iota_m)=0$ and $\omega(\iota_m)=-(n-1)s(m)$.
The equivalences follow from Theorem~\ref{thm:stable} and the equality
$\ker s=[M_n,J]$.
\end{proof}

In particular, if $n-1\ne0$ in $K$, $1\leq j<k\leq n$, and $a\in M_n$
satisfies $\bar a\ne0$, then conjugation by $1+a[b_j,b_k]$ is stably wild.

\begin{proposition}\label{extra:rank-two}
Over any field $K$, every IA automorphism of $M_2$ is inner.
For $m$ in the commutator ideal $J$ of $M_2$, the inner automorphism
$\iota_m$ is stably tame if and only if it is stably liftable, if and
only if $m\in[M_2,J]$. If these conditions hold, its extension fixing
three additional free generators is tame in $M_5$.
\end{proposition}
\begin{proof}
Use the notation of Section~2 in rank two. Since
$\ker d=R_2v_{12}$, the matrix description in
Lemma~\ref{alg:matrix}, which also holds in rank two, implies that
every IA automorphism $\varphi$ of $M_2$ has a Jacobian matrix
$M_\varphi=I_2+v_{12}(f_1,f_2)$, where $f_1,f_2\in R_2$.
Since $\det M_\varphi=1$, we obtain $d_2f_1-d_1f_2=0$.
Since $d_1,d_2$ are relatively prime, there exists $h\in R_2$ such that
$f_1=hd_1$ and $f_2=hd_2$. Thus $M_\varphi=I_2+hv_{12}d$.
Write $m=h[b_1,b_2]$. Since $[m,b_i]=-d_im$ and
$\nu(m)=-hv_{12}$, we obtain $M_{\iota_m}=I_2+hv_{12}d$.
Therefore, $\varphi=\iota_m$.

Denote by $\varphi^+$ the extension of $\iota_m$ to $M_3$ fixing $b_3$,
and by $\widehat\iota_m$ conjugation by $1+m$ in $M_3$.
Since $\widehat\iota_m(b_3)=b_3-d_3m$ and $\widehat\iota_m$ fixes
the commutator ideal of $M_3$ pointwise, we obtain
$\varphi^+=\widehat\iota_m\alpha_{3;12}(d_3h)$.
By Proposition~\ref{extra:inner} in rank three and the coefficient
formula in Proposition~\ref{tr:one-row},
\[
 \Psi(\widehat\iota_m)=(0,-2s(m)),\qquad
 \Psi(\alpha_{3;12}(d_3h))=(0,s(m)),
\]
where $s(m)=h(t,t)\,\mathrm dt_1\wedge\mathrm dt_2$ in rank three.
Thus $\Psi(\varphi^+)=(0,-s(m))$. By Theorem~\ref{thm:stable},
$\iota_m$ is stably tame if and only if it is stably liftable, if and
only if $h(t,t)=0$. This last equality is equivalent to
$h\in(d_1,d_2)R_2$. Since $J=R_2[b_1,b_2]$ in rank two and
$[M_2,J]=(d_1,d_2)J$, this is equivalent to $m\in[M_2,J]$.
The stabilization bound follows from Theorem~\ref{thm:stable}
in rank three.
\end{proof}

\section{Tameness and tame coordinates}\label{assoc:tameness}

\subsection{Tameness on \texorpdfstring{$\Gamma_n$}{Gamma n}}

Suppose that $n\geq5$, or that $n=4$ and $\operatorname{char}K\ne3$.
Fix $j<k$, $\varphi_V\in U_{jk}$ and $s\notin\{j,k\}$.
Since $R_n=K[r,d]$, write $V_i=f_i+\sum_{t=1}^n d_tg_{it}+h_i$ for
$i\notin\{j,k\}$, where $f_i,g_{it}\in K[r]$ and $h_i\in\mathfrak d^2$.
By Lemma~\ref{lem:difference}(i),(iii), $h_ie_i\in L_{jk}$ and
$d_tg_{it}e_i\in L_{jk}$ for $t\ne i$. By part (ii) of that lemma,
$g_{ii}(d_ie_i-d_se_s)\in L_{jk}$ for $i\notin\{j,k,s\}$. Therefore,
\[
 V\equiv\sum_{i\notin\{j,k\}} f_ie_i+d_spe_s\pmod{L_{jk}},
 \qquad p=\sum_{i\notin\{j,k\}} g_{ii}\in K[r].
\]
By equation~\eqref{tr:fixed-commutator} and the vanishing of $\Psi$ on
$T\cap G$, the trace pair of $\varphi_V$ is
\[
 \Psi(\varphi_V)=(D(t)\eta,(p(t)-D(t))\eta),
 \qquad D=\sum_{i\notin\{j,k\}}\frac{\partial f_i}{\partial r_i},
 \qquad \eta=\mathrm dt_j\wedge\mathrm dt_k.
\]
Thus if $\Psi(\varphi_V)=0$, then $p=0$ and
$\sum_{i\notin\{j,k\}}\partial f_i/\partial r_i=0$. In particular,
$V$ is congruent modulo $L_{jk}$ to a divergence-free column with
coefficients in $K[r]$.

\begin{proposition}\label{prop:fixedcomm}
Let $\operatorname{char}K=0$, $n\geq4$ and $1\leq j<k\leq n$. Then:
\begin{enumerate}
\item[(i)] For every $\varphi_V\in U_{jk}$ and every
$s\in\{1,\ldots,n\}\setminus\{j,k\}$, there exists $q\in R_n$ such that
$\varphi_V\alpha_{s;jk}(q)^{-1}\in U_{jk}\cap T$.
\item[(ii)] $U_{jk}\cap\ker\Psi\subseteq T$.
\end{enumerate}
\end{proposition}

\begin{proof}
\noindent\textit{(i)}. Retain the notation of the preceding reduction.
Fix $i\notin\{j,k,s\}$ and let $m\geq0$. Since $K$ has characteristic
zero, the powers $(r_s+\lambda r_i)^m$, $\lambda\in K$, span the
homogeneous polynomials of degree $m$ in $r_i,r_s$, by the binomial
formula and the Vandermonde determinant. For $h\in K[r_t:t\notin\{i,s\}]$,
the automorphism $\alpha_{i;jk}(hr_s^m)$ is elementary. Conjugate it
by the elementary linear automorphism mapping $b_s$ to $b_s+\lambda b_i$.
By equation~\eqref{eq:coefficient-conjugation}, we obtain
\[
 h(r_s+\lambda r_i)^m(e_i-\lambda e_s)\in L_{jk}.
\]
Expanding $f_i$ into a finite sum of such powers with coefficients in
$K[r_t:t\notin\{i,s\}]$, we obtain $f_ie_i-a_ie_s\in L_{jk}$ for some
polynomial $a_i\in K[r]$. Applying this for every $i\notin\{j,k,s\}$
yields $V\equiv(g+d_sp)e_s\pmod{L_{jk}}$ for some $g\in K[r]$.
Taking $q=g+d_sp$, we obtain
$\varphi_V\alpha_{s;jk}(q)^{-1}=\varphi_{V-qe_s}\in U_{jk}\cap T$.

\medskip\noindent
\textit{(ii)}. Suppose that $\Psi(\varphi_V)=0$. Then $p=0$, and the
calculation in (i) gives $V\equiv ge_s\pmod{L_{jk}}$ for some $g\in K[r]$.
Thus $\varphi_V\alpha_{s;jk}(g)^{-1}\in T$ and $\Psi(\alpha_{s;jk}(g))=0$. By equation~\eqref{tr:fixed-commutator},
$\partial g/\partial r_s=0$. Since $K$ has characteristic zero, $g$ is
independent of $r_s$, so $\alpha_{s;jk}(g)$ is elementary. Hence
$\varphi_V$ is tame.
\end{proof}

There is also a bounded-degree version of Proposition~\ref{prop:fixedcomm}.
Suppose that $\operatorname{char}K=p>0$ and that either $n\geq5$ or $n=4$
and $p\ne3$. For a given $\varphi_V\in U_{jk}$, the coefficient-transfer conclusion
holds if every diagonal coefficient $V_i(r,r)$ has total degree less
than $p$; under this condition, $\Psi(\varphi_V)=0$ also implies that
$\varphi_V$ is tame. Indeed, in the coefficient-transfer step,
all binary degrees are less than $p$. The binomial coefficients are
then nonzero, and $K$ has enough elements for the required Vandermonde
matrices. The transferred polynomial $g$ has total degree less than
$p$. If its derivative with respect to $r_s$ vanishes, then $g$ is
independent of $r_s$. The difference-ideal terms are removed by
Lemma~\ref{lem:difference} without a degree restriction.

\begin{proposition}\label{gen:hamiltonian}
Let $K$ be an arbitrary field, let $n\geq4$, let $i,s,j,k$ be pairwise
distinct with $j<k$, and let $F\in K[X,Y]$. Write $c=[b_j,b_k]$.
Consider the automorphism $\varphi$ fixing the generators other than
$b_i,b_s$ and mapping
\[
 b_i\longmapsto b_i+F_Y(\ell_i,\ell_s)c,\qquad
 b_s\longmapsto b_s-F_X(\ell_i,\ell_s)c,
\]
where $F_X,F_Y$ are the partial derivatives of $F$.
\begin{enumerate}
\item[(i)] If $\operatorname{char}K=0$, or if
$\operatorname{char}K=p>0$ and $\deg F<p$, then $\varphi$ is a product
of linear conjugates of elementary automorphisms.
\item[(ii)] If $n\geq5$, then $\varphi$ is tame over every field $K$.
The same conclusion holds for $n=4$ if $K$ is infinite and
$\operatorname{char}K\ne3$.
\end{enumerate}
\end{proposition}

\begin{proof}
By the definition of $U_{jk}$, $\varphi\in U_{jk}$. Since the columns
in $U_{jk}$ add under composition, it suffices to consider the summands
of $F$.

\medskip\noindent
\textit{(i)}. Under the stated hypotheses, every homogeneous component
of $F$ of degree $m\geq1$ is a linear combination of $m$-th powers
of linear forms. In characteristic $p$, this follows from $m<p$:
the binomial coefficients are nonzero and $K$ has at least $m+1$
elements. For $F=\lambda(aX+bY)^m$, the column of $\varphi$ is
\[
 \lambda m(a\ell_i+b\ell_s)^{m-1}(be_i-ae_s).
\]
If $(a,b)\ne(0,0)$, the nonzero linear form $ab_i+bb_s$ is fixed by
$\varphi$. Choose a second linear form in $b_i,b_s$ independent of it.
The increment of this second form is a scalar multiple of
$(a\ell_i+b\ell_s)^{m-1}c$. Thus, in these linear coordinates,
$\varphi$ is elementary. The change of coordinates fixes $b_j,b_k$.
For constant $F$, the automorphism is the identity.

\medskip\noindent
\textit{(ii)}. Let $n\geq5$ and choose $u\notin\{i,s,j,k\}$.
By Proposition~\ref{end:spare-coordinate}, the columns
\[
 \begin{aligned}
 &F_Y(r_i,r_s)e_i-r_uF_{YX}(r_i,r_s)e_u,\\
 &-F_X(r_i,r_s)e_s+r_uF_{XY}(r_i,r_s)e_u
 \end{aligned}
\]
belong to $L_{jk}$. Adding them yields
$F_Y(r_i,r_s)e_i-F_X(r_i,r_s)e_s\in L_{jk}$.
Word reversal interchanges the left and right multiplication variables
and negates $c$; taking the inverse then proves the assertion.

Let $n=4$, with $K$ infinite and $\operatorname{char}K\ne3$.
It suffices to take $F=\kappa X^aY^b$ for $\kappa\in K$ and $a,b\geq0$.
If $a=0$ or $b=0$, the corresponding automorphism is elementary.
Otherwise let $\beta_\lambda$ map $b_s$ to $b_s+\lambda b_i^a$
and fix the other generators. Write
\[
 H_a=\sum_{v=0}^{a-1}\ell_i^vr_i^{a-1-v},\qquad
 G_\lambda=(\ell_s+\lambda\ell_i^a)^b.
\]
By equation~\eqref{eq:coefficient-conjugation}, applied to the elementary
map $\alpha_{i;jk}(\kappa\ell_s^b)$, we obtain
$\kappa G_\lambda(e_i-\lambda H_ae_s)\in L_{jk}$ for all $\lambda\in K$.
By the Vandermonde determinant, the coefficient of $\lambda$ in this
polynomial column is a linear combination of its evaluations. Each
scalar multiple of an evaluation belongs to $L_{jk}$ by varying $\kappa$.
By additivity of $L_{jk}$, we obtain
$\kappa(b\ell_i^a\ell_s^{b-1}e_i-\ell_s^bH_ae_s)\in L_{jk}$.
Since $H_a-a\ell_i^{a-1}\in d_iR_n$, Lemma~\ref{lem:difference}(i)
allows us to replace $H_a$ by $a\ell_i^{a-1}$. This proves the assertion.
\end{proof}

For a fixed polynomial $F$, the rank-four conclusion in
Proposition~\ref{gen:hamiltonian}(ii) also applies to some finite fields.
For a monomial $X^aY^b$ with $a,b\geq1$, the interpolation polynomial
has degree at most $b+1$, so $b+2$ distinct field elements suffice.
By interchanging the two variables, we obtain the sufficient bound
$|K|\geq\min(a,b)+2$. Thus the conclusion holds in rank four and
characteristic different from three whenever this bound holds for
each monomial of $F$ involving both variables.

\begin{proposition}\label{prop:J}
Let $\operatorname{char}K=0$ and $n\geq5$. Then $\Gamma_n\cap\ker\Psi\subseteq T$.
\end{proposition}

\begin{proof}
Let $K_n=\langle U_{jk}\cap\ker\Psi:1\leq j<k\leq n\rangle$.
By Proposition~\ref{prop:fixedcomm}(ii), $K_n\subseteq T\cap\ker\Psi$.
For related arguments in the Lie case, see
\cite[Lemma 6.1 and Proposition 6.3(i)]{MiasnikovShestakov}.
Let $\alpha=\alpha_{i;uv}(f)$ be a generator of $\Gamma_n$, where $u<v$,
and fix $j<k$. Choose $s\in\{1,\ldots,n\}\setminus\{u,v,j,k\}$.
By Proposition~\ref{prop:fixedcomm}(i) and Theorem~\ref{intro:trace},
there exists $\alpha'=\alpha_{s;uv}(g)$ with
$\alpha(\alpha')^{-1}\in U_{uv}\cap\ker\Psi\subseteq K_n$.

Let $\beta\in U_{jk}$ and $w=[b_j,b_k]$. Since $R_nw$ is a two-sided
ideal and $\alpha'$ fixes $b_j,b_k$ and acts $R_n$-linearly on $J$,
$\alpha'$ fixes $R_nw$ pointwise. Both $\alpha'$ and $\beta$ induce
automorphisms of $M_n/R_nw$, and $\beta$ induces the identity.
Thus $\alpha'\beta(\alpha')^{-1}$ induces the identity on this quotient
and fixes $b_j,b_k$, so it belongs to $U_{jk}$. By the additivity of
$\Psi$, $[\alpha',\beta]\in U_{jk}\cap\ker\Psi\subseteq K_n$.
If $\beta\in U_{jk}\cap\ker\Psi$, then $\alpha'\beta(\alpha')^{-1}\in K_n$.
Since $\alpha(\alpha')^{-1}\in K_n$, also $\alpha\beta\alpha^{-1}\in K_n$.
The generating family of $\Gamma_n$ is closed under inverses.
Therefore, $K_n\trianglelefteq\Gamma_n$.

In $\Gamma_n/K_n$ the images of $\alpha$ and $\alpha'$ coincide,
and the images of $\alpha'$ and $\beta$ commute. Since $\alpha$ is an
arbitrary generator and $\beta$ belongs to an arbitrary $U_{jk}$,
$\Gamma_n/K_n$ is abelian. Every $\varphi\in\Gamma_n$ can thus be
written modulo $K_n$ as $\prod_{1\leq j<k\leq n}\varphi_{jk}$, where
$\varphi_{jk}\in U_{jk}$. If $\Psi(\varphi)=0$, then
$\sum_{j<k}\Psi(\varphi_{jk})=0$. By equation~\eqref{tr:fixed-commutator},
both components of $\Psi(\varphi_{jk})$ are polynomial multiples of
$\mathrm dt_j\wedge\mathrm dt_k$. By the linear independence of these
forms over $P$, $\Psi(\varphi_{jk})=0$ for every $j<k$. Thus
$\varphi\in K_n\subseteq T$.
\end{proof}

\subsection{Tameness}

\begin{proof}[Proof of Theorem~\ref{thm:criterion}]
Let $\operatorname{char}K=0$, $n\geq5$ and $t\in\mathscr S_n$. To prove $t\Gamma_n\subseteq\Gamma_nT$, we may
permute the generators and assume that $t$ fixes $b_2,\ldots,b_n$ and
that $t^{-1}(b_1)$ belongs to the subalgebra generated by $b_1,b_2,b_3$.
Let $\gamma\in\Gamma_n$. For each factor $\alpha_{i;jk}(p)$ of a
factorization of $\gamma$ into the generators of $\Gamma_n$, choose
$u\in\{1,\ldots,n\}\setminus\{2,3,j,k\}$. By Proposition~\ref{prop:fixedcomm}(i),
there exists $q\in R_n$ such that
$\alpha_{i;jk}(p)\alpha_{u;jk}(q)^{-1}\in T$. By Theorem~\ref{intro:trace},
these two factors have the same traces. Replacing the factors of
$\gamma$ in this way, we obtain $\gamma'\in\Gamma_n$ with
$\Psi(\gamma')=\Psi(\gamma)$.

If $\alpha'$ is a factor of $\gamma'$ changing $b_u$, then $\alpha'$
fixes $t^{-1}(b_v)$ for every $v\ne u$: for $v\ne1$ this element is
$b_v$, and for $v=1\ne u$ it involves only $b_1,b_2,b_3$.
Thus $t\alpha't^{-1}$ fixes all free generators other than $b_u$.
Since $G$ is normal in $\Aut(M_n)$, $t\alpha't^{-1}\in\Gamma_n$, and
hence $t\gamma't^{-1}\in\Gamma_n$. By Proposition~\ref{prop:J},
$(\gamma')^{-1}\gamma\in T$. Therefore,
$t\gamma=(t\gamma't^{-1})(t(\gamma')^{-1}\gamma)\in\Gamma_nT$.
Thus $t\Gamma_nT\subseteq\Gamma_nT$. Since $\gamma\Gamma_nT=\Gamma_nT$
for $\gamma\in\Gamma_n$ and $1\in\Gamma_nT$, by
Theorem~\ref{thm:generation} we obtain $G\subseteq\Gamma_nT$.

Suppose that $\varphi\in G$ and $\Psi(\varphi)=0$. Write
$\varphi=\gamma\tau$, where $\gamma\in\Gamma_n$ and $\tau\in T\cap G$.
By Theorem~\ref{intro:trace}, $\Psi(\tau)=0$, so $\Psi(\gamma)=0$.
By Proposition~\ref{prop:J}, $\gamma\in T$, and therefore $\varphi\in T$.
The other implications follow from Theorems~\ref{intro:trace} and
\ref{thm:stable} and the lifting of elementary automorphisms.
\end{proof}

\subsection{The trace quotient and homogeneous representatives}\label{extra:section}

In this subsection, $n\geq3$ and $W=\Omega^2_{P/K}\oplus\Omega^2_{P/K}$.

By Theorems~\ref{intro:trace} and \ref{thm:stable}, the quotient of $G$ by
its stably tame subgroup is isomorphic to $(W,+)$ if $n\geq4$, or if
$n=3$ and $\operatorname{char}K\ne2$.

For each $i<j$, choose $k\notin\{i,j\}$. For
$\alpha\in\mathbb Z_{\geq0}^n$, write
$\ell^\alpha=\prod_{a=1}^n\ell_a^{\alpha_a}$,
$t^\alpha=\prod_{a=1}^nt_a^{\alpha_a}$ and $|\alpha|=\sum_{a=1}^n\alpha_a$.
For $\lambda\in K$, define
\[
 R_{\alpha,ij}(\lambda)=\alpha_{k;ij}\left(\frac{\lambda\ell^\alpha\ell_k}{\alpha_k+1}\right),
 \qquad
 L_{\alpha,ij}(\lambda)=\alpha_{k;ij}(\lambda d_k\ell^\alpha),
\]
where the first formula requires $(\alpha_k+1)1_K\ne0$. For $\lambda\ne0$,
the defined automorphisms have degree $|\alpha|+3$.

\begin{corollary}\label{extra:homogeneous-basis}
Let $\operatorname{char}K=0$ and fix the index $k$ for each pair $i<j$.
The images of $R_{\alpha,ij}(1)$ and $L_{\alpha,ij}(1)$ form a
homogeneous $K$-basis of $G/\ker\Psi$, equipped with the vector-space
structure of $W$. The component with trace coefficients of degree $q\geq0$
has dimension $2\binom n2\binom{n+q-1}{q}$ and is represented by homogeneous IA Chein
automorphisms of degree $q+3$.
\end{corollary}
\begin{proof}
By Proposition~\ref{tr:one-row}, the trace pairs of
$R_{\alpha,ij}(\lambda)$ and $L_{\alpha,ij}(\lambda)$ are
$(\lambda t^\alpha\,\mathrm dt_i\wedge\mathrm dt_j,0)$ and
$(0,\lambda t^\alpha\,\mathrm dt_i\wedge\mathrm dt_j)$, respectively.
The monomial two-forms form a $K$-basis of $\Omega^2_{P/K}$, and counting
monomials of degree $q$ yields the dimension formula.
\end{proof}

In characteristic $p>0$, the formula for $R_{\alpha,ij}(\lambda)$
remains valid whenever $p\nmid\alpha_k+1$, and the index
$k\notin\{i,j\}$ may be chosen separately for each monomial.
The formula for $L_{\alpha,ij}(\lambda)$ works in every characteristic.
In particular, every pair of homogeneous two-forms whose coefficients
have degree
\[
 q<(n-2)(p-1)
\]
is attained by products of these representatives, each having a
homogeneous increment of degree $q+3$. Indeed, if $|\alpha|=q$,
some index $k\notin\{i,j\}$ satisfies $\alpha_k<p-1$, so its denominator
is nonzero. The dimension of this space of trace pairs is
$2\binom n2\binom{n+q-1}{q}$. The point is that these trace pairs have representatives with homogeneous
increments of the specified degree.

\begin{remark}\label{extra:basis-scope}
In characteristic zero, for $n\geq5$, by Theorem~\ref{thm:criterion}, $\ker\Psi=T\cap G$.
Thus $T\cap G$ is normal in $\Aut(M_n)$, and the preceding results
describe $G/(T\cap G)$. The description of $G/\ker\Psi$ does not determine
the full abelianization of $G$. The basis is minimal in the vector-space sense;
we do not claim a minimal normal generating set under tame conjugation,
which acts by polynomial pullback and can mix homogeneous components.
\end{remark}

\subsection{Tame coordinates}

\begin{corollary}\label{prop:stabilized-coordinates}
Let $n\geq4$ and let $\varphi\in\Aut(M_n)$ induce a tame automorphism
of $P$. Suppose that $I\subseteq\{1,\ldots,n\}$ satisfies $|I|\leq n-4$,
or that $\operatorname{char}K\ne2$ and $|I|\leq n-3$. Then a tame
automorphism of $M_{n+1}$ agrees with $\varphi$ on all $b_i$ for $i\in I$
and fixes $b_{n+1}$. If $\ker\Psi\subseteq T$ in rank $n$, there is such
a tame automorphism in rank $n$ with the prescribed images.
\end{corollary}
\begin{proof}[Proof of the corollary and Theorem~\ref{thm:coordinate}]
Choose $\sigma\in T$ inducing $\bar\varphi$ and write
$\eta=\sigma^{-1}\varphi\in G$. By Proposition~\ref{tr:stabilizers}, choose
$\psi\in G_I$ with $\Psi(\psi)=\Psi(\eta)$. Then
$\tau=\sigma\eta\psi^{-1}=\varphi\psi^{-1}$ agrees with $\varphi$ on
$b_i$ for $i\in I$. Since $\eta\psi^{-1}\in\ker\Psi$, by
Theorem~\ref{thm:stable} the extension of $\tau$ fixing $b_{n+1}$ is
tame. If $\ker\Psi\subseteq T$ in rank $n$, then $\tau\in T$.
In particular, for $\operatorname{char}K=0$ and $n\geq5$, by
Theorem~\ref{thm:criterion} this holds for $|I|\leq n-3$, proving
Theorem~\ref{thm:coordinate}.
\end{proof}

\begin{proposition}\label{prop:coordinate-sharpness}
Let $n\geq3$ and let $K$ be an arbitrary field. There exists an IA
automorphism $\varphi$ of $M_n$ such that no automorphism of $M_n$
induced by an automorphism of $F_n$ agrees with $\varphi$ on
$b_3,\ldots,b_n$. In particular, the bound $n-3$ in
Theorem~\ref{thm:coordinate} is optimal.
\end{proposition}
\begin{proof}
Let $\varphi=\alpha_{3;12}(\ell_3)$. By
Proposition~\ref{tr:one-row}, $\mu(\varphi)=\mathrm dt_1\wedge\mathrm dt_2$.
Suppose that an automorphism $\tau$ of $M_n$ induced by an automorphism
of $F_n$ agrees with $\varphi$ on $b_3,\ldots,b_n$. Then
$\sigma=\varphi^{-1}\tau$ fixes $b_3,\ldots,b_n$. By the crossed
homomorphism identity in Section~\ref{tr:section},
using $\mu(\tau)=0$ and $\bar\varphi=\operatorname{id}$, we obtain
$\mu(\sigma)=-\mathrm dt_1\wedge\mathrm dt_2$.

The automorphism $\sigma$ and its inverse preserve the ideal generated
by $b_3,\ldots,b_n$. Denote by $\sigma_0$ the automorphism induced on
$M_2$ after factoring out this ideal, and by $\sigma_0^+$ its extension
to $M_n$ fixing $b_3,\ldots,b_n$. Let $\vartheta$ be the specialization
of polynomial differential forms defined by $t_i,\mathrm dt_i\mapsto0$
for $i\geq3$ and fixing $t_1,t_2,\mathrm dt_1,\mathrm dt_2$, with its
image regarded in $\Omega^2_{P/K}$. We first establish that
$\mu(\sigma_0^+)=\vartheta(\mu(\sigma))$.

Choose an endomorphism $f$ of $F_n$ inducing $\sigma$ and fixing
$x_3,\ldots,x_n$. Denote by $f_0$ the endomorphism of $F_2$ induced by
$f$ after setting $x_3=\cdots=x_n=0$. Thus $f_0$ induces $\sigma_0$.
Let $\theta$ be the endomorphism of $\mathcal F$ mapping $t_i,U_i$ to
zero for $i\geq3$ and fixing $t_1,t_2,U_1,U_2$. By the first-letter
decomposition defining $D$ in Section~\ref{tr:section}, the first two
entries of $\theta(D(h))$ for $h\in F_n$ are the derivatives in rank
two of $h|_{x_3=\cdots=x_n=0}$. Since $f(x_i)=x_i$ for $i\geq3$,
we obtain
\[
 \theta(X_f)=\begin{pmatrix}X_{f_0}&0\\Q&I_{n-2}\end{pmatrix}
 =\begin{pmatrix}X_{f_0}&0\\0&I_{n-2}\end{pmatrix}
  \begin{pmatrix}I_2&0\\Q&I_{n-2}\end{pmatrix}.
\]
Here $Q\in\Mat_{n-2,2}(\mathcal F)$, $\diag(X_{f_0},I_{n-2})$ is the derivative matrix of the
extension of $f_0$ to $F_n$, and the second factor is invertible over
$\mathcal F$. By Proposition~\ref{tr:matrix-trace}(i),(ii),(v),
$\Omega_R(\sigma_0^+)=\vartheta(\Omega_R(\sigma))$. Word reversal
commutes with specialization and extension, so the corresponding
equality holds for $\Omega_L$ and hence for $\mu$.

By the Jung--van der Kulk theorem \cite{Jung,VanderKulk}, every
polynomial automorphism in two variables over $K$ is tame. Choose
a tame automorphism $\beta$ of $M_2$ inducing $\bar\sigma_0$ and
write $\sigma_0=\beta\eta$, where $\eta$ is IA. By the proof of
Proposition~\ref{extra:rank-two}, the extension of $\eta$ fixing a
third generator has zero $\mu$-trace. Compatibility with adjoining
free generators gives $\mu(\eta^+)=0$ in rank $n$. Since $\beta^+$ is tame, $\mu(\sigma_0^+)=\overline{\beta^+}^*\mu(\eta^+)=0$.
Consequently,
$0=\vartheta(\mu(\sigma))=-\mathrm dt_1\wedge\mathrm dt_2$,
a contradiction.
\end{proof}

\section{Generators of the almost tame group}\label{tame:section}

In the polynomial case, generation by linear automorphisms and a square
shear in characteristic zero was proved by Yagzhev under the
radical-closure assumption \cite{Yagzhev}. For the general
characteristic-zero result (Derksen's theorem), see
\cite[Theorem~5.2.1 and Section~5.2]{VanDenEssen}. The elementary
construction in Lemma~\ref{tame:symmetrized} adapts the power-generation
and polarization method to associative increments.

\subsection{The augmentation-preserving tame subgroup}

In this subsection, let $n\geq4$ and $\operatorname{char}K=0$.

Write
\[
 H_0=\langle\operatorname{GL}_n(K),\varepsilon,\sigma\rangle.
\]
In this subsection we use $C_i(f)$ with $f$ independent of $b_i$ and
$f(0)=0$. Conjugation by $b_i\mapsto\lambda b_i$, $\lambda\in K^\times$,
sends $C_i(f)$ to $C_i(\lambda^{-1}f)$, and
$C_i(f)C_i(g)=C_i(f+g)$ for such $f,g$.

\begin{lemma}\label{tame:symmetrized}
Let $1\leq i\leq n$. For every polynomial $p$ in the variables
$t_j$, $j\ne i$, with $p(0)=0$, its fully symmetrized associative lift
$\operatorname{sym}(p)$ satisfies $C_i(\operatorname{sym}(p))\in H_0$.
\end{lemma}
\begin{proof}
For $a\geq1$ and $j_1,\ldots,j_a\ne i$, the fully symmetrized lift of a monomial is
\[
 \operatorname{sym}(t_{j_1}\cdots t_{j_a})
 =\frac{1}{a!}\sum_{\pi\in S_a}b_{j_{\pi(1)}}\cdots b_{j_{\pi(a)}}.
\]
Extend this operation $K$-linearly. It commutes with linear changes of
variables and sends a power of a commutative linear form to the same
power of the corresponding associative linear form.

For pairwise distinct $i,j,k$, conjugating $C_i(b_j^2)$ by
$b_j\mapsto b_j+b_k$ and composing with $C_i(-b_j^2-b_k^2)$ gives
$C_i(b_jb_k+b_kb_j)\in H_0$. By permutation of the generators,
$C_i([b_j,b_k])\in H_0$. Their product is $C_i(2b_jb_k)$, so
$C_i(b_jb_k)\in H_0$. For $j\ne i$, $C_i(b_j)$ and $C_i(b_j^2)$ already belong to $H_0$. For $a\geq3$, choose $k\notin\{i,j\}$. Direct evaluation gives
\[
 [C_k(b_j^{a-1}),C_i(b_jb_k)]=C_i(b_j^a).
\]
By induction, $C_i(b_j^a)\in H_0$ for every $a\geq1$ and $j\ne i$.
Since $K$ has characteristic zero, powers of linear forms in the variables
$t_j$, $j\ne i$, span the homogeneous polynomials of each degree by
the multinomial formula and interpolation. Linear changes of the generators
$b_j$, $j\ne i$, give $C_i(L^a)\in H_0$ for every such associative linear
form $L$. By linearity of symmetrization and the composition and scaling
formulas above, $C_i(\operatorname{sym}(p))\in H_0$ for every $p$ with $p(0)=0$.
\end{proof}

\begin{lemma}[Elementary automorphisms from Lie polynomials]
\label{tame:lie}
For $1\leq i\leq n$, if $m$ belongs to the Lie subalgebra generated by the
$b_j$, $j\ne i$, then $C_i(m)\in H_0$.
\end{lemma}
\begin{proof}
For linear forms $m$ in the $b_j$, $j\ne i$, we have $C_i(m)\in H_0$.
For $m\in J$ and $z\in M_n$, write $mu_z=[m,z]$.

For distinct $a,b$ with $a,b\ne i$, write
$m_r=[b_a,b_b]u_{b_b}^r$.  The automorphism $C_i(m_0)$ is a permutation conjugate
of $\sigma$.  Choose $j\notin\{i,a,b\}$, which is possible since
$n\geq4$.  Inductively,
\[
 [C_j(m_{r-1}),C_i([b_j,b_b])]=C_i(m_r),\qquad r\geq1.
\]
Both factors fix $m_{r-1}$, so this identity follows by applying the
four factors to the free generators.

For linear forms $a,z_0,\ldots,z_r$ in the $b_j$, $j\ne i$, and $r\geq0$, write
\[
 S(a;z_0,\ldots,z_r)
   =\sum_{\ell=0}^r[a,z_\ell]
                    \prod_{0\leq h\leq r,\ h\ne\ell}u_{z_h}.
\]
Substituting $z=\sum_{h=0}^r\lambda_hz_h$ in $[a,z]u_z^r$, the
coefficient of $\lambda_0\cdots\lambda_r$ is $r!S(a;z_0,\ldots,z_r)$.
By interpolation and division by $r!$, $S(a;z_0,\ldots,z_r)$ is a linear
combination of words $[a,z]u_z^r$.
By commutation of adjoints and the Jacobi identity, we obtain
\[
 S(a;b,c_1,\ldots,c_r)-S(b;a,c_1,\ldots,c_r)
   =(r+2)[a,b]u_{c_1}\cdots u_{c_r}.
\]
Indeed, singling out $b$ and $a$ gives twice the word on the right
without the factor $r+2$, and each of the other $r$ summands is the same
word, by $[a,c]u_b-[b,c]u_a=[a,b]u_c$. Dividing by $r+2$, we obtain
that every iterated commutator in the $b_j$, $j\ne i$, is a linear combination of words
$[a,z]u_z^r$. Since these words with $a,z$ linearly independent are linear
substitutions of $m_r$, and the words with dependent $a,z$ vanish, the corresponding elementary
maps belong to $H_0$. Together with the linear forms, these span the Lie subalgebra generated by the $b_j$, $j\ne i$.
\end{proof}

The commutator ideal of the subalgebra generated by the $b_j$, $j\ne i$,
is spanned by the elements $p(\ell)m$, where $p\in K[t_j:j\ne i]$ and
$m$ is an iterated commutator in the $b_j$, $j\ne i$. Indeed, expand
the coefficients of $[b_j,b_k]$, $j,k\ne i$, using $r_a=\ell_a-d_a$.
On the commutator ideal, multiplication by $d_a$ is the operator
$m\mapsto[b_a,m]$.

\begin{lemma}\label{tame:multiplication}
For $1\leq i\leq n$, every $p\in K[t_j:j\ne i]$ and every element $m$ of
the derived algebra of the Lie subalgebra generated by the $b_j$, $j\ne i$,
the elementary
map $C_i(p(\ell)m)$ belongs to $H_0$.
\end{lemma}
\begin{proof}
Induct on the degree of $p$, uniformly over the elements $m$ of the
derived Lie subalgebra. Degree zero follows from Lemma~\ref{tame:lie}.
We may assume $p$ homogeneous of degree $a\geq1$. By the polarization
in the proof of that lemma, it suffices to consider a Lie word in two linearly independent linear forms in the $b_j$, $j\ne i$.
After a linear change of these generators, applied also to $p$, the forms
are two generators distinct from $b_i$. Choose $j\ne i$ such that $b_j$
does not occur in $m$; this is possible since $n\geq4$.

Choose a homogeneous polynomial in the $t_k$, $k\ne i$, of degree $a+1$ whose partial derivative with respect to $t_j$ is $p$. By
Lemma~\ref{tame:symmetrized}, its fully symmetrized lift $F$ satisfies
$C_i(F)\in H_0$. By Lemma~\ref{tame:lie}, also $C_j(m)\in H_0$.
Both $b_i$ and $b_j$ are absent from $m$. In the expansion of a word of
$F$ under $C_j(m)$, terms with two or more insertions of $m$ vanish by
$J^2=0$. Each occurrence of $b_j$ contributes the product of the
commutative left and right coefficients, multiplied by $m$. By the
product formula for $\nu$, the sum of these coefficients is $\nu_j(F)$,
the $j$-th entry of $\nu(F)$. Thus
\[
 [C_j(m),C_i(F)]=C_i\bigl(C_j(m)(F)-F\bigr)
                 =C_i(\nu_j(F)m).
\]
Since $\nu_j(F)(\ell,\ell)=p(\ell)$ and $\nu_j(F)$ is homogeneous of
degree $a$, every monomial of $\nu_j(F)-p(\ell)$ in the variables
$\ell,d$ has degree at most $a-1$ in $\ell$ and positive degree in $d$.
Multiplication of $m$ by a monomial in $d$ gives an element of the
derived algebra of the Lie subalgebra generated by the $b_k$, $k\ne i$.
By induction, $C_i((\nu_j(F)-p(\ell))m)\in H_0$. Composing its inverse
with $C_i(\nu_j(F)m)$ gives $C_i(p(\ell)m)\in H_0$.
\end{proof}

For the corresponding assertion concerning polynomial automorphisms,
see \cite[Section~2.6]{BersonEssenWright}.

\begin{lemma}\label{alg:augmentation}
Let $K$ be any field and $n\geq1$. The subgroup generated by the
augmentation-preserving Chein automorphisms equals
$\ATAut(M_n)\cap\Aut_0(M_n)$. The corresponding assertion holds for
elementary automorphisms and the tame group.
\end{lemma}
\begin{proof}
Write $\rho_a(b_k)=b_k+a_k$ for $a\in K^n$. Let $\varphi$ be a Chein
automorphism fixing the generators other than $b_i$, and let $a'_k$
be the constant term of $(\rho_a\varphi)(b_k)$, $1\leq k\leq n$.
Then $\psi=\rho_a\varphi\rho_{a'}^{-1}$ preserves the augmentation.
For $k\ne i$, we have $a'_k=a_k$, so $\psi(b_k)=b_k$.
Thus $\psi$ is Chein. If $\varphi(b_i)=\lambda b_i+u$, where $u$
belongs to the subalgebra generated by the other generators, then
$\psi(b_i)=\lambda b_i+\rho_a(u)-\bar u(a)$, so $\psi$ is elementary.

Let $\varphi_1,\ldots,\varphi_s$ be Chein (respectively elementary)
automorphisms. Starting with $\rho_0=\mathrm{id}$ and applying the equality
$\rho_a\varphi=\psi\rho_{a'}$ successively, we obtain
\[
 \varphi_1\cdots\varphi_s=\psi_1\cdots\psi_s\rho_c,
\]
where each $\psi_j$ is a Chein (respectively elementary) automorphism
preserving the augmentation. If $\varphi_1\cdots\varphi_s$ preserves the
augmentation, then $c=0$. The reverse inclusions follow from the definitions.
\end{proof}

\begin{theorem}[Tame generation]
\label{tame:theorem}
For $\operatorname{char}K=0$ and $n\geq4$,
\[
 \operatorname{TAut}_0(M_n)
    =\langle\operatorname{GL}_n(K),\varepsilon,\sigma\rangle.
\]
\end{theorem}
\begin{proof}
Let $f$ belong to the subalgebra generated by the $b_j$, $j\ne i$,
with $f(0)=0$. By Lemma~\ref{tame:symmetrized}, the lift
$g=\operatorname{sym}(\bar f)$ satisfies
$C_i(g)\in H_0$. The difference $f-g$ belongs to the
commutator ideal of the subalgebra generated by the $b_j$, $j\ne i$.
By its spanning description and
Lemma~\ref{tame:multiplication}, $C_i(f-g)\in H_0$. Hence $C_i(f)=C_i(g)C_i(f-g)\in H_0$.
Together with scalings, these give every augmentation-preserving elementary automorphism.

By Lemma~\ref{alg:augmentation}, we obtain the asserted equality.
The reverse inclusion is
immediate from the definitions.
\end{proof}

\subsection{Generation by one nonlinear automorphism}\label{end:compression}

Let $n\geq4$. Retain the six maps of Section~1 and write $c=[b_2,b_3]$ and $c'=[b_2,b_4]$. Define
\[
 A=C_1((1+b_1+b_1^2)c),\qquad
 B=C_1((1+b_1)[c',b_1]),\qquad \zeta=AB.
\]
Retain $\Theta$ from Theorem~\ref{main:theorem}. By Lemma~\ref{alg:chein},
$A$ and $B$ are commuting IA automorphisms.  Since $\zeta$ fixes $b_2$, our
composition convention gives
\[
 (\zeta\varepsilon)(b_1)=\zeta(b_1+b_2^2)
       =\zeta(b_1)+b_2^2,
 \qquad \Theta=\zeta\varepsilon.
\]
Thus $\Theta$ is an augmentation-preserving automorphism.  Its degree
is four: after setting $b_4=0$, the degree-four component of $\Theta(b_1)$ is $b_1^2c$,
which is nonzero by torsion-freeness of $J$.

\begin{proposition}\label{end:compression-prop}
Let $n\geq4$ and $\operatorname{char}K\ne2$. Then
\[
 \langle\operatorname{GL}_n(K),\Theta\rangle
 =\langle\operatorname{GL}_n(K),
             \varepsilon,\sigma,\rho,\tau,\alpha,\chi\rangle.
\]
\end{proposition}
\begin{proof}
The inclusion from left to right follows from the definitions of $A,B$
and $\Theta=\zeta\varepsilon$.  For the reverse inclusion, write
$H=\langle\operatorname{GL}_n(K),\Theta\rangle$.
Let $s$ negate $b_3$ and $b_4$ and fix the other generators.
It fixes $\varepsilon$ and sends $\zeta$ to $\zeta^{-1}$.  Hence
\begin{equation*}
 \Theta(s\Theta s^{-1})^{-1}
   =\zeta\varepsilon(\zeta^{-1}\varepsilon)^{-1}
   =\zeta^2\in H.
\end{equation*}
No commutation of $\zeta$ with $\varepsilon$ is used in this equality.
Conjugating $\zeta^2$ by the linear map $b_2\mapsto\tfrac12b_2$
gives $\zeta$: both $c$ and $c'$ contain $b_2$ exactly once, and all
other displayed coefficients depend on $b_1$ only.  It follows that
$\zeta\in H$ and $\varepsilon=\zeta^{-1}\Theta\in H$.

Let $s_3$ negate $b_3$ alone.  Then $s_3\zeta s_3^{-1}=A^{-1}B$.
Since $A$ and $B$ commute, we obtain
\[
 \zeta(s_3\zeta s_3^{-1})^{-1}=A^2,
 \qquad \zeta(s_3\zeta s_3^{-1})=B^2.
\]
Conjugating both squares by $b_2\mapsto b_2/2$, we obtain $A,B\in H$.

Write $x=b_1$ and $y=b_4$, and write $C_x,C_y$ for substitutions
changing $x,y$, respectively. Since $[x,y]c=0$, left multiplication
by $x$ and $y$ commutes on $R_nc$. Let $s_x$ negate $x$ and fix the
other generators. Then
\[
 A=C_x((1+x+x^2)c),\qquad s_xAs_x^{-1}=C_x((-1+x-x^2)c).
\]
Their product is $C_x(2xc)$. By conjugation with $b_2\mapsto b_2/2$,
we obtain $\rho=C_x(xc)\in H$. Hence
\[
 D=A\rho^{-1}=C_x((1+x^2)c)\in H.
\]
For the linear maps $s_\pm:x\mapsto x\pm y$ fixing the other generators,
write $D_\pm=s_\pm Ds_\pm^{-1}$. Then
\[
 D_\pm=C_x((1+x^2\pm2xy+y^2)c).
\]
The fixed-target increments add, so
\[
 D_+D_-^{-1}=C_x(4xyc),\qquad
 D_+D_-D^{-2}=C_x(2y^2c).
\]
Conjugating by suitable nonzero scalings of $b_2$, we obtain
$X=C_x(xyc),Y=C_x(y^2c)\in H$. By interchanging $x$ and $y$, we obtain
$X'=C_y(xyc),Y'=C_y(x^2c)\in H$.

Let $\beta$ be the linear map $y\mapsto y+x$, fixing the other generators.
Direct evaluation yields
\[
 \begin{aligned}
 (\beta X\beta^{-1})(x)&=x+(xy+x^2)c,\\
 (\beta X\beta^{-1})(y)&=y-(xy+x^2)c.
 \end{aligned}
\]
The automorphisms $\beta X\beta^{-1},X,X',Y'$ belong to the abelian group
$U_{23}$. By adding their increments, we obtain
\[
 \beta X\beta^{-1}X^{-1}X'Y'=C_x(x^2c)=\alpha.
\]
Therefore $\alpha\in H$, and $\sigma=D\alpha^{-1}\in H$.

The increment of the conjugate of $B$ by $b_1\mapsto-b_1$ is
$[c',b_1]-b_1[c',b_1]$. By adding and subtracting this increment and
that of $B$, and then scaling $b_2$ by $1/2$, we isolate
$[c',b_1]$ and $b_1[c',b_1]$. By interchanging $b_3,b_4$, we obtain
$\tau,\chi\in H$.
\end{proof}

\subsection{Independence of the six generators}
\label{end:independence}

Let $n\geq4$. Set $\mathcal S=\{\varepsilon,\sigma,\rho,\tau,\alpha,\chi\}$ and,
for $s\in\mathcal S$, define
\begin{equation*}
 H_{\le s}=
 \left\langle\operatorname{GL}_n(K),\;
       r\in\mathcal S\setminus\{s\}:\deg r\le\deg s\right\rangle.
\end{equation*}
Here $\deg C_1(h)=\deg h$ for the six maps.

\begin{lemma}\label{tr:kernel}
Let $n\geq3$ and let $K$ be an arbitrary field. Let $\delta$ be any of the homomorphisms
$\mu,\omega,\mathrm d\mu,\mathrm d\omega$ on $G$, where $\mathrm d$ is the
exterior derivative, and let $N=\ker\delta$. Then $N$ is normal in
$\Aut(M_n)$, $NT$ is a subgroup and $(NT)\cap G=N$. In particular,
if $\varphi_1,\ldots,\varphi_s\in N$, then every IA element of
$\langle T,\varphi_1,\ldots,\varphi_s\rangle$ belongs to $N$.
\end{lemma}

\begin{proof}
By Theorem~\ref{intro:trace} and $\mathrm d\circ g^*=g^*\circ\mathrm d$ for
$g\in\Aut(P)$, $N$ is normal in $\Aut(M_n)$. Thus $NT$ is a subgroup.
By Theorem~\ref{intro:trace}, $T\cap G\subseteq N$. If $nt\in G$ for $n\in N$ and
$t\in T$, then $t\in T\cap G\subseteq N$. Therefore, $(NT)\cap G=N$.
The subgroup generated by $T$ and $\varphi_1,\ldots,\varphi_s$ is
contained in $NT$, proving the last assertion.
\end{proof}

\begin{theorem}\label{end:independence-thm}
Let $n\geq4$ and $\operatorname{char}K\ne2$. For every $s\in\mathcal S$,
$s\notin H_{\le s}$.
\end{theorem}
\begin{proof}
Write $\eta=\mathrm dt_2\wedge\mathrm dt_3$.
By Proposition~\ref{tr:one-row}, we obtain
\begin{equation*}
 \begin{array}{c|cc}
       &\mu&\omega\\ \hline
 \sigma&0&0\\
 \rho&\eta&0\\
 \tau&0&-\eta\\
 \alpha&2t_1\eta&0\\
 \chi&0&-t_1\eta
 \end{array}
\end{equation*}
The polynomial image of
$H_{\le\varepsilon}=\langle\operatorname{GL}_n(K),\sigma\rangle$
is linear, whereas $\varepsilon$ induces the nonlinear elementary automorphism
$t_1\mapsto t_1+t_2^2$.  This excludes $\varepsilon$.

For $\sigma$, use the word-reversal anti-automorphism $\iota$ of $M_n$.  Every linear automorphism and $\varepsilon$ commute
with $\iota$: the two resulting anti-homomorphisms agree on every free
generator.  Hence every member of
$H_{\le\sigma}=\langle\operatorname{GL}_n(K),\varepsilon\rangle$
commutes with $\iota$.  Since $\iota(c)=-c$ and $2c\ne0$, we obtain
$\iota\sigma\iota=\sigma^{-1}\ne\sigma$. Thus $\sigma\notin H_{\le\sigma}$.

Since the linear automorphisms and $\varepsilon$ belong to $T$, we
apply Lemma~\ref{tr:kernel} to $H_{\le\rho}$, $H_{\le\tau}$,
$H_{\le\alpha}$ and $H_{\le\chi}$.

The IA generators $\sigma,\tau$ have zero $\mu$-trace.  Thus
$H_{\le\rho}\subseteq(\ker\mu)T$, whereas
$\mu(\rho)=\eta\ne0$.  Similarly, $\sigma,\rho$ have zero
$\omega$-trace, so
$H_{\le\tau}\subseteq(\ker\omega)T$, whereas
$\omega(\tau)=-\eta\ne0$.

Every other listed IA generator has closed $\mu$-trace: its only
possibly nonzero such trace is the constant form $\mu(\rho)=\eta$.
Therefore, $H_{\le\alpha}\subseteq(\ker \mathrm d\mu)T$.  But
\[
 \mathrm d\mu(\alpha)=2\mathrm dt_1\wedge \mathrm dt_2\wedge \mathrm dt_3\ne0.
\]
Finally, every other listed IA generator has closed $\omega$-trace,
so $H_{\le\chi}\subseteq(\ker \mathrm d\omega)T$, while
\[
 \mathrm d\omega(\chi)=-\mathrm dt_1\wedge \mathrm dt_2\wedge \mathrm dt_3\ne0.
\]
By Lemma~\ref{tr:kernel}, $\alpha\notin H_{\le\alpha}$ and $\chi\notin H_{\le\chi}$.
\end{proof}

The characteristic restriction in Theorem~\ref{end:independence-thm}
is necessary for the full list. In characteristic two,
\[
 (b_2+b_3)^2-b_2^2-b_3^2=[b_2,b_3].
\]
By conjugating $\varepsilon$ by $b_2\mapsto b_2+b_3$ and subtracting the
two square increments, we obtain
$\sigma\in\langle\GL_n(K),\varepsilon\rangle$.

\begin{remark}\label{end:independence-scope}
The four trace arguments remain valid when the tame group replaces
the linear group and $\varepsilon$ in these four subgroups.
They do not require a section of
$\operatorname{Aut}(M_n)\to\operatorname{Aut}(P)$.
\end{remark}

\subsection{Generation of the almost tame group}\label{gen:section}

\begin{proof}[Proof of Theorem~\ref{main:theorem}]
Let $n\geq4$ and $\operatorname{char}K=0$. Write $H=\langle\GL_n(K),\varepsilon,\sigma,\rho,\tau,\alpha,\chi\rangle$.
By Theorem~\ref{tame:theorem}, $T_0\subseteq H$. We prove that $U_{jk}\subseteq H$
for every $1\leq j<k\leq n$.

Fix $j<k$, choose distinct indices $i,s\notin\{j,k\}$, and write
$c=[b_j,b_k]$ and $\eta=\mathrm dt_j\wedge\mathrm dt_k$. The permutation
conjugates $a=C_s(b_s^2c)$ and $b=C_s(b_s[c,b_s])$ of $\alpha,\chi$,
respectively, belong to $H\cap U_{jk}$. By Proposition~\ref{tr:one-row},
$\Psi(a)=(2t_s\eta,0)$ and $\Psi(b)=(0,-t_s\eta)$.
For $m\geq1$ and $\lambda\in K$, let $g$ be the elementary automorphism
mapping $b_s$ to $b_s+\lambda b_i^m$ and fixing the other generators.
Then $g\in T_0\subseteq H$. Since $g$ fixes $b_j,b_k$ and preserves the
two-sided ideal $R_nc$, conjugation by $g$ preserves the property of
fixing all generators other than $b_s$ and mapping $b_s$ to $b_s+h$ with $h\in R_nc$.
Thus $[g,a],[g,b]\in H\cap U_{jk}$. By Theorem~\ref{intro:trace},
\[
 \Psi([g,a])=(2\lambda t_i^m\eta,0),\qquad
 \Psi([g,b])=(0,-\lambda t_i^m\eta).
\]
Since $\lambda$ is arbitrary and $2\ne0$ in $K$, all trace pairs
$(\lambda t_i^m\eta,0)$ and $(0,\lambda t_i^m\eta)$ are obtained.
For $m=0$, permutation conjugates of $\rho,\tau$ followed by scaling
$b_j$ supply all constant pairs of the same form.

For scalars $\lambda_v\in K$, $v\ne i$, conjugation by the linear map
$b_i\mapsto b_i+\sum_{v\ne i}\lambda_v b_v$ preserves $U_{jk}$: this map
fixes $b_j,b_k$ and preserves $R_nc$, and every element of $U_{jk}$
induces the identity modulo $R_nc$. By equivariance, the trace coefficients
of the conjugates are scalar multiples of powers of
$t_i+\sum_{v\ne i}\lambda_vt_v$. Powers of forms with nonzero coefficient
of $t_i$ are scalar multiples of these powers. For a form $L$ independent
of $t_i$, interpolation in $(t_i+\lambda L)^m$ supplies $L^m$.
By the spanning property in the proof of Lemma~\ref{tame:symmetrized}
and additivity of the traces, we obtain
$\Psi(H\cap U_{jk})=P\eta\oplus P\eta$.

Given $\varphi\in U_{jk}$, choose $\psi\in H\cap U_{jk}$ satisfying
$\Psi(\psi)=\Psi(\varphi)$. Then $\varphi\psi^{-1}\in U_{jk}\cap\ker\Psi$.
By Proposition~\ref{prop:fixedcomm}(ii), $\varphi\psi^{-1}\in T$.
It preserves the augmentation, so $\varphi\psi^{-1}\in T_0\subseteq H$,
and hence $\varphi\in H$.

By Lemma~\ref{alg:chein}, $\Gamma_n$ is generated by the $U_{jk}$, so
$\Gamma_n\subseteq H$. Every augmentation-preserving Chein automorphism
is a product of an augmentation-preserving elementary automorphism and
an IA Chein automorphism. By Lemma~\ref{alg:augmentation}, we obtain
$\ATAut_0(M_n)\subseteq H$. The reverse inclusion follows from the
definitions of the generators.

The assertion concerning independence follows from Theorem~\ref{end:independence-thm}.
By Proposition~\ref{end:compression-prop},
$\ATAut_0(M_n)=\langle\GL_n(K),\Theta\rangle$. Since this group contains
nonlinear automorphisms, one nonlinear generator is necessary.
Adjoining translations gives the corresponding generation of $\ATAut(M_n)$.
\end{proof}

\begin{corollary}\label{end:cubic-insufficient}
Let $n\geq4$ and let $K$ be an arbitrary field. Set
\[
 H_3=\langle\operatorname{GL}_n(K),\varepsilon,\sigma,\rho,\tau\rangle.
\]
Then $A_m\notin H_3$ whenever $m\geq2$ and $m(m-1)1_K\ne0$, and
$B_q\notin H_3$ whenever $q\geq1$ and $q1_K\ne0$.
In particular, $B_1=\chi\notin H_3$ over every field, so the four
listed maps of degrees at most three do not generate the almost tame
group modulo linear automorphisms.
\end{corollary}
\begin{proof}
Write $\eta=\mathrm dt_2\wedge\mathrm dt_3$.
All the listed IA generators have both trace components closed.
By Lemma~\ref{tr:kernel}, applied to $\mathrm d\mu$ and $\mathrm d\omega$,
every IA element of $H_3$ has both traces closed. On the other hand,
\[
 \mathrm d\mu(A_m)=m(m-1)t_1^{m-2}\mathrm dt_1\wedge\eta
 \qquad(m\geq2),
\]
and
\[
 \mathrm d\omega(B_q)=-q t_1^{q-1}\mathrm dt_1\wedge\eta
 \qquad(q\geq1).
\]
These forms are nonzero under the respective scalar hypotheses.
Taking $q=1$ proves the last assertion in every characteristic.
\end{proof}

\subsection{An obstruction in positive characteristic}
\label{end:positive-characteristic-section}

\begin{proposition}\label{end:positive-characteristic}
Let $n\geq4$ and $\operatorname{char}K=p>0$. The elementary automorphism
\[
 C_1(b_2^{p-1}b_3^{p-1}\cdots b_n^{p-1})
\]
does not belong to either of the groups
\[
 \langle\GL_n(K),\varepsilon,\sigma,\rho,\tau,\alpha,\chi\rangle,
 \qquad \langle\GL_n(K),\Theta\rangle.
\]
These exclusions remain valid after adjoining all translations.
Consequently, the generation assertions of Theorems~\ref{tame:theorem}
and~\ref{main:theorem}, with their specified generators, fail over every
field of positive characteristic.
\end{proposition}
\begin{proof}
We use an obstruction in the polynomial quotient $P$.
Write
\[
 \lambda=t_1\,\mathrm dt_2\wedge\cdots\wedge\mathrm dt_n,
 \qquad \mathrm{vol}=\mathrm d\lambda.
\]
For $g\in\Aut(P)$, its Jacobian determinant $\delta(g)$ is a nonzero
constant. Since $g^*\mathrm{vol}=\delta(g)\mathrm{vol}$, the form
$g^*\lambda-\delta(g)\lambda$ is closed. Define
\[
 \mathfrak f(g)=[g^*\lambda-\delta(g)\lambda]
 \in H^{n-1}_{\mathrm{dR}}(P/K),
\]
where the algebraic de Rham cohomology is the quotient of the closed
polynomial $(n-1)$-forms by the exact ones. With our composition convention,
\[
 \mathfrak f(gh)=g^*\mathfrak f(h)+\delta(h)\mathfrak f(g).
\]
This identity and the invertibility of $g^*$ imply that
$\{g\in\Aut(P):\mathfrak f(g)=0\}$ is a subgroup.

We first show that it contains $\GL_n(K)$. For a diagonal scaling,
$g^*\lambda=\delta(g)\lambda$. Consider an elementary linear addition
$t_a\mapsto t_a+ct_b$, where $a\ne b$ and $c\in K$. Its determinant is one.
If $a,b\geq2$, the difference $g^*\lambda-\lambda$ is zero: the extra wedge term has a repeated factor.
If $a=1$, the difference is
$c t_b\,\mathrm dt_2\wedge\cdots\wedge\mathrm dt_n$.
Choose $s\in\{2,\ldots,n\}\setminus\{b\}$. Up to the wedge-order sign,
a primitive is
\[
 c t_st_b\,\mathrm dt_2\wedge\cdots
 \wedge\widehat{\mathrm dt_s}\wedge\cdots\wedge\mathrm dt_n.
\]
Its additional derivative in $t_b$ vanishes by repetition of
$\mathrm dt_b$. Finally, if $a\geq2$ and $b=1$, the difference is,
up to sign, $c t_1$ times the wedge containing all $\mathrm dt_j$
except $\mathrm dt_a$. Choose $s\notin\{1,a\}$, multiply the coefficient
by $t_s$ and omit $\mathrm dt_s$ from that wedge. The resulting form,
with the appropriate sign, is a primitive: its additional derivative
in $t_1$ vanishes by repetition of $\mathrm dt_1$.
Thus every elementary linear addition has zero class. Since these
additions and the diagonal scalings generate the linear group,
$\mathfrak f$ vanishes on $\GL_n(K)$.

Let $e$ be the polynomial shear $t_1\mapsto t_1+t_2^2$, fixing the
other variables. Then
\[
 e^*\lambda-\lambda
 =t_2^2\,\mathrm dt_2\wedge\cdots\wedge\mathrm dt_n
 =\mathrm d\bigl(-t_2^2t_3\,\mathrm dt_2
                  \wedge\mathrm dt_4\wedge\cdots\wedge\mathrm dt_n\bigr).
\]
Hence $\mathfrak f$ vanishes on $\langle\GL_n(K),e\rangle$.
It also vanishes on translations. Translations in $t_i$ for $i\geq2$
fix $\lambda$, and translating $t_1$ by $a\in K$ changes $\lambda$ by
\[
 a\,\mathrm dt_2\wedge\cdots\wedge\mathrm dt_n
 =\mathrm d\bigl(a t_2\,\mathrm dt_3\wedge\cdots\wedge\mathrm dt_n\bigr).
\]
Thus adjoining translations to the displayed subgroup still gives
only automorphisms with zero $\mathfrak f$-class.

In contrast, for the elementary polynomial automorphism
\[
 f(t_1)=t_1+\prod_{j=2}^n t_j^{p-1},\qquad f(t_i)=t_i\quad(i\geq2),
\]
we obtain
\[
 \mathfrak f(f)=
 \left[\left(\prod_{j=2}^n t_j^{p-1}\right)
       \mathrm dt_2\wedge\cdots\wedge\mathrm dt_n\right]\ne0.
\]
Indeed, the coefficient of $\mathrm dt_2\wedge\cdots\wedge\mathrm dt_n$
in an exact $(n-1)$-form is a signed sum of derivatives
$\partial h_j/\partial t_j$, $2\leq j\leq n$.
The monomial $\prod_{j=2}^n t_j^{p-1}$ has coefficient zero in each
such derivative: its only possible antecedent has exponent $p$
in the differentiated variable, and its derivative coefficient is zero.
Thus the displayed form, whose coefficient at this monomial is one, is
not exact.

The polynomial images of $\varepsilon$ and $\Theta$ are both $e$,
whereas $\sigma,\rho,\tau,\alpha,\chi$ have identity polynomial image.
Both groups in the statement have polynomial image
contained in $\langle\GL_n(K),e\rangle$. Since the polynomial image $f$
of the displayed elementary automorphism has nonzero $\mathfrak f$-class,
the automorphism belongs to neither group, even after translations are
adjoined. Since
$\langle\GL_n(K),\varepsilon,\sigma\rangle$ is contained in the first
group, the same obstruction applies to Theorem~\ref{tame:theorem}.
\end{proof}

In odd positive characteristic, Proposition~\ref{end:compression-prop}
still equates the two specified generating subgroups, while
Proposition~\ref{end:positive-characteristic} shows that both are proper
subgroups of $\ATAut_0(M_n)$. The obstruction concerns these specified
generators and does not exclude other generating sets.

The same obstruction also clarifies the distinction in
Theorem~\ref{thm:main}. For $n\geq4$, the polynomial image $\bar q$
of its mixed quadratic satisfies
\[
 \bar q^*\lambda-\lambda
 =t_2t_3\,\mathrm dt_2\wedge\cdots\wedge\mathrm dt_n
 =\mathrm d\bigl(t_2t_3t_4\,\mathrm dt_2\wedge\mathrm dt_3
                  \wedge\mathrm dt_5\wedge\cdots\wedge\mathrm dt_n\bigr).
\]
For $n=4$, the exterior product beginning with $\mathrm dt_5$ is empty.
Since the elementary map from Proposition~\ref{end:positive-characteristic}
is excluded, $\pi(Q_n)$ is a proper subgroup of the augmentation-preserving
polynomial tame group in every positive characteristic. This does
not obstruct normal generation of $G$: every IA Chein automorphism,
and every conjugate of one, has identity polynomial image.

\section*{Use of AI}
OpenAI's ChatGPT 6 was used for checking calculations and arguments, for literature
searches, and for editing. The authors have verified all statements and
proofs and are responsible for them, for the citations, and for the final
presentation.

\end{document}